\documentclass[11pt,reqno]{amsart}

\usepackage[a4paper,margin=1in]{geometry}
\usepackage{amsmath,amssymb,amsthm,mathtools,mathrsfs}
\usepackage{enumitem}
\usepackage{microtype}
\usepackage{xcolor}
\usepackage[nocompress]{cite}
\usepackage[colorlinks=true,citecolor=blue,linkcolor=blue,urlcolor=blue]{hyperref}

\numberwithin{equation}{section}

\newtheorem{theorem}{Theorem}[section]

\newtheorem{corollary}[theorem]{Corollary}
\newtheorem{lemma}{Lemma}[section]
\theoremstyle{definition}
\newtheorem{assumption}{Assumption}[section]

\newtheorem{admissible}[assumption]{Admissibility condition}
\theoremstyle{remark}
\newtheorem{remark}{Remark}[section]

\AtBeginDocument{\begingroup\setbox0=\hbox{$\mathbb R$}\endgroup}
\title[Recovery from Finite-Time Passive Observation]
{Recovering Evolution Equations from a Single \\ Finite-Time Passive Boundary Observation}
\author{Lu Chen}
\address[Lu Chen]{Key Laboratory of Algebraic Lie Theory and Analysis, Ministry of Education, School of Mathematics and Statistics, Beijing Institute of Technology, Beijing 100081, PR China}
\email{chenlu5818804@163.com}

\author{Yan Jiang}
\address[Yan Jiang]{Department of Mathematics, City University of Hong Kong, Hong Kong SAR, China}
\email{yjian24@cityu.edu.hk}

\author{Hongyu Liu}
\address[Hongyu Liu]{Department of Mathematics, City University of Hong Kong, Hong Kong SAR, China}
\email{hongyu.liuip@gmail.com, hongyliu@cityu.edu.hk}

\author{Longyue Tao}
\address[Longyue Tao]{Department of Mathematics, City University of Hong Kong, Hong Kong SAR, China}
\email{sdyctly@163.com, longyue.tao@my.cityu.edu.hk}

\author{Siqin Zheng}
\address[Siqin Zheng]{Department of Mathematics, City University of Hong Kong, Hong Kong SAR, China}
\email{siqzheng@cityu.edu.hk}
\date{\today}
\hypersetup{
	pdfauthor={Lu Chen, Yan Jiang, Hongyu Liu, Longyue Tao, and Siqin Zheng},
	pdftitle={Recovering Evolution Equations from a Single Finite-Time Passive Boundary Observation}
}

\begin{document}

	\begin{abstract}
		The simultaneous recovery of unknown initial data and medium coefficients from a single passive boundary observation is a fundamental challenge in inverse problems, with broad potential applications in biomedical imaging, geophysical exploration, and passive sensing.
		A central difficulty arises from the inherently finite duration of practical observations, which may leave essential information about the unknowns unobserved.
		In this work, we develop a novel theoretical framework for simultaneous recovery in evolution equations from finite-time passive observations.
		For the acoustic wave equation with initial pressure \(f\) and sound speed \(c\), we assume that \(f/c^2\) factors into two spatial profiles.
		With the longitudinal profile prescribed, we quantify how the ambiguity in recovering \(f/c^2\) diminishes with increasing observation time, without assuming wave decay.
		When both profiles are unknown, we establish conditional Lipschitz stability for the joint recovery of \(f\) and \(c\) from a single Dirichlet measurement over a sufficiently long time interval.
		For a more general hyperbolic equation, arbitrarily short observations on suitable portions of two adjacent faces uniquely determine the initial data and conductivity.
		Under additional regularity, nondegeneracy, and geometric assumptions, we derive an explicit sufficient time for recovering the sound speed from the entire boundary.
		For parabolic and Schr\"odinger equations, limited-time Dirichlet observations can even determine the full time history of the boundary Cauchy data. A suitable sequence of observation times suffices in the parabolic case, while any nonempty open time interval suffices in the Schr\"odinger case.
	\end{abstract}
	
	
	\maketitle
	
	\section{Introduction}\label{sec:intro}
	
	\subsection{Mathematical setup and main results}\label{subsec:intro-setup}
	
	We investigate the simultaneous recovery of unknown initial data and medium coefficients in evolution equations from a single finite-time passive boundary observation. We consider the evolution equation
	\begin{equation}\label{eq:intro-general}
		\mathcal{D}_t u - \nabla\cdot(\sigma\nabla u) + Vu = 0 \qquad \text{in } \mathbb{R}^n \times (0,\infty),
	\end{equation}
	where the temporal operator $\mathcal{D}_t$ is taken to be $\mu^{-1}\partial_t$, $-\mathrm{i}\partial_t$, or $c^{-2}\partial_t^2$, corresponding to the parabolic, Schr\"odinger, and hyperbolic equations, respectively. From an operator semigroup viewpoint, all three cases share a unified evolution structure governed by the elliptic operator $\mathcal{L}u \coloneqq -\nabla\cdot(\sigma\nabla u) + Vu$ (with the hyperbolic equation cast as a standard first-order system in $(u,\partial_t u)^\top$).
	
	The specific coefficient choices and structural assumptions used in our recovery results are stated in Section~\ref{sec:mainresults}. The initial condition is $u(\cdot,0)=f$, supplemented by $\partial_t u(\cdot,0)=h$ in the hyperbolic case.
	
	Let \(\Omega\subset\mathbb{R}^n\) be a bounded domain with boundary \(\Gamma=\partial\Omega\). The initial data and medium inhomogeneities are supported in \(\overline\Omega\), so that the evolution takes place in a known homogeneous background outside \(\Omega\). Without imposing any excitation during the evolution, we observe the boundary trace of the resulting field over a finite time interval:
	\begin{equation}\label{eq:intro-observation}
		\mathcal{M}_T \coloneqq u|_{\Gamma\times(0,T)}.
	\end{equation}
	The inverse boundary problem is to recover both the initial data and the medium coefficients from this single passive observation, namely,
	\begin{equation}\label{eq:intro-inverse}
		\mathcal{M}_T \longrightarrow \text{initial data and medium coefficients}.
	\end{equation}
	The precise assumptions and measurement framework are given in Sections~\ref{sec:mainresults} and~\ref{sec:forward}.
	
	In our previous work~\cite{chen2026determining}, we developed a unified framework for joint recovery from a single full-time passive boundary observation.
	That work also established a finite-time reduction for hyperbolic equations under a condition of finite signal extinction near the observation boundary.
	In practice, data acquisition may end while the field is still active.
	We therefore study what a single finite-time measurement can determine without assuming signal extinction.
	Our main results are summarized below.
	\begin{enumerate}[label=\textit{(\roman*)},leftmargin=*]
		\item \textit{Recovery rates for the acoustic quotient without wave decay assumptions.}
		For \(\sigma\equiv1\), \(V\equiv0\) and \(h=0\), suppose that \(f/c^2\) is a product of an unknown transverse profile and a prescribed longitudinal profile.
		Theorems~\ref{thm:quotient} and~\ref{thm:quotient-interior} bound the ambiguity in \(f/c^2\) in terms of the terminal wave fields.
		Theorem~\ref{thm:quotient-rates} further provides explicit recovery rates in terms of the observation time alone, without any decay assumption.

		\item \textit{Joint stability for the initial pressure and sound speed.}
		When both profiles of \(f/c^2\) are unknown, we impose additional regularity, nondegeneracy, and geometric assumptions.
		A single sufficiently long Dirichlet measurement then uniquely determines \(f\) and \(c\) with Lipschitz stability in \(L^2\) (Theorem~\ref{thm:fullpair}).
		This result also requires no wave decay assumption.
		Theorem~\ref{thm:fullpair-unique} gives an explicit sufficient observation time for uniqueness.
		
		\item \textit{Joint recovery for general hyperbolic equations.}
		Under the prescribed spatial structure and a nondegeneracy condition, arbitrarily short observations on suitably chosen portions of two adjacent faces uniquely determine \(f,h,\sigma\) (Theorem~\ref{thm:general-hyperbolic-faces}).
		Both portions can have arbitrarily small surface measure.
		For recovery of \(c\) from observations on the entire boundary, Theorem~\ref{thm:general-hyperbolic} gives an explicit sufficient observation time under a geometric condition on one of the two metrics.
		
		\item \textit{Temporal continuation for parabolic and Schr\"odinger equations.}
		For the parabolic equation, Dirichlet samples at the times \(T/k\), \(k=1,2,\ldots\), or more generally at distinct times satisfying~\eqref{eq:heat-sampling}, uniquely determine the boundary Cauchy data for all positive times.
		For the Schr\"odinger equation, the weak Dirichlet trace on any nonempty open time interval uniquely determines the Cauchy data for all real times.
		These results extend the joint uniqueness theorems in~\cite{chen2026determining} to the observation sets in Corollary~\ref{cor:other-evolutions-recovery}.
	\end{enumerate}
	
	\subsection{Background and related work}\label{subsec:related-work}

	Inverse problems based on passive observations arise naturally in various imaging and sensing applications. 
	A prominent example is thermoacoustic and photoacoustic tomography (TAT/PAT) \cite{wang2015pattat}, where the initial acoustic pressure carries information about energy absorption inside an object and is to be recovered from ultrasound signals recorded on the observation boundary. 
	A commonly used mathematical model for TAT/PAT \cite{kuchment2015pattat} corresponds to the special case \(\sigma\equiv1\), \(V\equiv0\) and \(h=0\) of the hyperbolic equation considered in this work.
	Conventional reconstruction methods typically assume that the sound speed \(c\) is known \cite{hristova2008tat,stefanov2009thermoacoustic}. 
	In heterogeneous media, however, uncertainty in the sound speed may compromise the reconstruction of the initial pressure \(f\), motivating the joint recovery of both quantities.
	More broadly, many coupled-physics imaging modalities rely on a two-step reconstruction procedure, where uncertainties in the evolution model may affect the recovery of internal quantities such as initial data and thereby propagate into the subsequent parameter inversion \cite{bal2013hybrid}.
	The difficulty of this joint inverse problem is reflected in the instability of the linearized inverse problem for TAT/PAT \cite{stefanov2013instability}.

	Beyond biomedical imaging, passive observations play an important role in geophysical exploration, including passive seismic imaging \cite{thurber1983earthquake,li2020seismic} and geomagnetic anomaly detection \cite{deng2019geomagnetic,deng2020geomagnatic}, as well as in passive radar \cite{griffiths2005radar} and Wi-Fi sensing \cite{tan2015wifi,li2021wifi}. Despite their different physical mechanisms, these applications share the challenge of extracting information from observed signals without freely prescribing the excitation. Since practical measurements are necessarily limited in time, a fundamental question is whether finite-time passive observations suffice for joint recovery.

	Classical inverse problems for evolution equations typically concern the recovery of individual unknowns, such as initial data in a known medium \cite{bardos1992sharp,klibanov2013thermoacoustic} or medium coefficients with prescribed initial data or boundary excitations \cite{baudouin2002uniqueness,bukhgeim1981global,imanuvilov2022inverse,klibanov1992inverse,klibanov2013carleman,stefanov2013recovery}. 
	The simultaneous recovery of initial data and medium coefficients from passive observations has also received considerable attention.
	For wave equations, joint uniqueness of \((f,c)\) from full-time passive boundary observations has been established under various structural, nondegeneracy, and geometric conditions~\cite{liu2015determining,knox2020determining,kian2025determination}.
	For piecewise constant sound speeds, joint uniqueness and conditional stability have also been derived~\cite{kian2026uniqueness}.
	Beyond second-order equations, joint uniqueness of the density and the initial data has been established for the plate equation from full-time passive boundary measurements under suitable structural assumptions~\cite{gao2023inverse}.
	Our previous work \cite{chen2026determining} developed a unified framework for the joint recovery of initial data and medium coefficients in hyperbolic, parabolic, and Schr\"odinger equations from a single passive boundary observation over an infinite time interval.
	
	Several studies have addressed joint recovery from finite-time observations of hyperbolic equations. 
	In bounded domains with absorbing boundary conditions, joint uniqueness of \((f,c)\) has been established under a condition of relative uncertainty \cite{acosta2019recovery}, while Lipschitz stability has been obtained for the recovery of a star-shaped inclusion and the initial pressure, assuming known phase speeds, a common initial velocity, small acoustic contrast, and a reverse inequality relating the unknowns \cite{kian2025recovery}. 
	In the whole space, Carleman estimates and observability inequalities were employed in \cite{liu2013recovery} to establish joint uniqueness of \((f,c)\), assuming a known initial velocity \(h\) satisfying \(|\Delta h|\geq r_0>0\).
	Further results have been obtained under additional constraints linking \(f\) and \(c\), including joint uniqueness among pairs sharing the same quotient \(f/c^2\) \cite{liu2026inverse} and Lipschitz stability under a prescribed constitutive relation \cite{moradifam2026simultaneous}.
	Under a related inequality coupling the differences of the unknown quantities, conditional Lipschitz stability has been established for divergence-form hyperbolic equations in bounded domains from full lateral Cauchy data \cite{ma2026lipschitz}. 
	From a different perspective, \cite{jiang2026fourier} investigated the effect of finite-time truncation on the recovery of initial-data-to-coefficient quotients for structured wave and heat equations, deriving quantitative estimates involving an unmeasured terminal-field residual from weighted generalized boundary data.
	
	For parabolic and Schr\"odinger equations, passive joint recovery has recently been investigated through inverse spectral methods.
	In one dimension, the convection coefficient and initial state can be recovered from endpoint Neumann samples accumulating at a positive time, under linked support conditions on the unknowns \cite{feizmohammadi2025reconstruction}.
	On known closed manifolds, joint uniqueness of the potential and initial data has been established from interior observations, assuming simplicity of sufficiently high eigenvalues and nonvanishing projections of the initial data onto the corresponding eigenfunctions \cite{feizmohammadi2025inverse}.
	The latter results use finite-time observations for parabolic equations and full-time observations for Schr\"odinger equations.

	Against this background, the present work builds on our full-time recovery framework~\cite{chen2026determining} to study joint recovery from finite-time observations.
	For the acoustic quotient, the difficulty in using a terminal-field estimate is that the wave remaining inside the domain at time \(T\) is unobserved.
	Equality of the measurements throughout \((0,T)\) forces each harmonic moment of the weighted wave difference to remain constant on \([0,T]\).
	The Laplace transform of the deviation of each moment from its initial value is therefore exponentially small in \(T\) on a fixed disk in the right half-plane.
	Continuation towards zero frequency bounds the moments of the quotient difference, and the product structure converts these bounds into recovery rates.

	For joint recovery of \(f\) and \(c\), a Carleman estimate first reduces the problem to controlling the quotient difference where the two sound speeds differ.
	We exploit the nondegeneracy condition to identify two regions in the homogeneous background, one in a transverse direction and the other in the longitudinal direction.
	In each region, at least one initial pressure is bounded away from zero.
	The product structure of \(f/c^2\) then allows us to control the quotient throughout \(\Omega\) from its restrictions to these two regions, where it coincides with the initial pressure difference and can be estimated using localized Carleman estimates.

	For the general hyperbolic equation, we exploit the large-parameter asymptotics of the Laplace transform.
	The exponentially small truncation error leaves the first two coefficients of the boundary expansion unchanged.
	The spatial structure of the unknowns then allows us to resolve a scaling ambiguity by comparing these coefficients on two adjacent faces.
	For the parabolic and Schr\"odinger equations, temporal continuation relies on the analyticity and growth bounds of the heat semigroup and the semiboundedness of the Schr\"odinger operator, respectively.
	
	\subsection{Organization of the paper}
	
	Section~\ref{sec:mainresults} states the main recovery results.
	Section~\ref{sec:forward} establishes the well-posedness of the forward problems, defines the weak boundary measurements, and presents two auxiliary results for the hyperbolic equation.
	Section~\ref{sec:tatpat-recovery} establishes the acoustic integral identities, the estimates for \(f/c^2\), and the joint Lipschitz stability and uniqueness results for \((f,c)\).
	Section~\ref{sec:general-hyperbolic} proves the two uniqueness results for the general hyperbolic equation.
	Section~\ref{sec:parabolic} establishes the temporal continuation of the parabolic and Schr\"odinger boundary data.
	Appendix~\ref{app:fixed-carleman} provides the Carleman estimates used in the proofs.
	
	\section{Main results}\label{sec:mainresults}

	Throughout the inverse analysis, we assume \(n\ge3\) and let \(\Omega\subset\mathbb{R}^n\) be a bounded Lipschitz domain with boundary \(\Gamma=\partial\Omega\) and connected exterior \(\Omega_{\mathrm{e}}=\mathbb{R}^n\setminus\overline\Omega\).
	We write \(u(t)\coloneqq u(\cdot,t)\) and denote the spatial trace on \(\Gamma\) by \(\gamma\).
	Unless otherwise specified, we use the weak boundary trace~\eqref{eq:weak-observation} in \(\mathcal{D}'((0,T);H^{1/2}(\Gamma))\) constructed in Section~\ref{sec:forward}.
	
	\subsection{The acoustic wave equation}\label{subsec:acoustic}
	
	We first consider the acoustic wave equation with zero initial velocity:
	\begin{equation}\label{eq:wave}
		\begin{cases}
			c^{-2}\partial_t^2 u - \Delta u = 0 & \text{in } \mathbb{R}^n \times (0,\infty), \\
			u(\cdot,0) = f, \quad \partial_t u(\cdot,0) = 0 & \text{in } \mathbb{R}^n.
		\end{cases}
	\end{equation}
	Throughout the acoustic inverse analysis, we assume that \(f\in L^2(\mathbb{R}^n)\) and \(c\in L^\infty(\mathbb{R}^n)\) are real-valued, with \(0<c_-\le c\le c_+<\infty\) almost everywhere, and that
	\[
	\operatorname{supp} f\cup\operatorname{supp}(c-1)\subseteq\overline\Omega.
	\]
	Here \(f\) represents the initial acoustic pressure and \(c\) the sound speed, and the goal is to recover the pair \((f,c)\) jointly from the passive Dirichlet trace~\eqref{eq:weak-observation}.

	Throughout this subsection, we assume that \(\Omega \Subset (-\pi,\pi)^n\).
	Writing \(x = (x', x_n) \in \mathbb{R}^{n-1} \times \mathbb{R}\), we identify \((-\pi,\pi)^{n-1}\) with the torus \(\mathbb{T}^{n-1} \coloneqq (\mathbb{R}/2\pi\mathbb{Z})^{n-1}\).

	\subsubsection{Observation time and recovery rates for the acoustic quotient}\label{subsec:quotient-results}

	When the observation terminates while the acoustic field is still active inside \(\Omega\), we begin by quantifying the resulting ambiguity in the quotient \(f/c^2\) in terms of the weighted terminal discrepancy.
	
	\begin{admissible}\label{ass:quotient-structure}
		Fix \(s > 0\), \(M > 0\), and a nonnegative, nonzero longitudinal profile \(\varphi \in L^2(\mathbb{R})\) compactly supported in \((-\pi,\pi)\).
		A configuration \((f,c)\) is admissible if
		\begin{equation}\label{eq:qclass}
			\frac{f(x',x_n)}{c(x',x_n)^2} = G(x')\varphi(x_n)
			\qquad \text{for a.e. } (x',x_n) \in (-\pi,\pi)^n,
		\end{equation}
		for some transverse profile \(G \in H^s(\mathbb{T}^{n-1})\) with \(\lVert G \rVert_{H^s(\mathbb{T}^{n-1})} \le M\).
	\end{admissible}
	
	In the following three theorems, let \((f_j, c_j)\) (\(j = 1, 2\)) satisfy Admissibility condition~\ref{ass:quotient-structure} with the same longitudinal profile \(\varphi\) and transverse profiles \(G_j\), and let \(u_j\) be the corresponding mild solutions of~\eqref{eq:wave}, with weak Dirichlet observations given by~\eqref{eq:weak-observation}.
	Fix \(T > 0\) and \(0 \le r < s\) such that \(\varphi \in H^r(\mathbb{R})\).
	
	\begin{theorem}\label{thm:quotient}
		If the Dirichlet measurements of \(u_1\) and \(u_2\) agree in \(\mathcal{D}'((0,T); H^{1/2}(\Gamma))\), then
		\begin{equation}\label{eq:outer}
			\left\lVert
			\frac{f_1}{c_1^2} - \frac{f_2}{c_2^2}
			\right\rVert_{H^r(\Omega)}
			\leq
			C\left[
			\log\left(
			\mathrm{e} +
			\frac{C}{
				\left\lVert c_1^{-2}u_1(T) - c_2^{-2}u_2(T) \right\rVert_{L^2(\Omega)}
			}
			\right)
			\right]^{-(s-r)},
		\end{equation}
		where the right-hand side is understood to vanish when the weighted terminal discrepancy is zero in \(\Omega\), in which case \(f_1/c_1^2 = f_2/c_2^2\) in \(\Omega\).
		The constant \(C\) depends only on \(n, r, s, \Omega, \varphi, M\).
	\end{theorem}
	
	We next turn to a local observation on the boundary of an interior cylinder \(K = K' \times J \Subset \Omega\).
	Here \(K' \subset (-\pi,\pi)^{n-1}\) is a bounded Lipschitz domain whose closure contains the transverse projections of the initial pressure supports, so that \(\operatorname{supp} f_j \subseteq \overline{K'} \times \mathbb{R}\) for \(j = 1, 2\), while \(J \subset (-\pi,\pi)\) is a nonempty open interval on which \(\varphi = 1\) almost everywhere; restricting \(f_j/c_j^2\) to \(K\) therefore captures the full transverse profile \(G_j\).
	
	In the next theorem, we consider the causal Cauchy data on \(\partial K\) defined by~\eqref{eq:tatpat-causal-traces} with \(D=K\).
	Agreement up to \(T\) is understood in the sense of distributions on \((-\infty,T)\), including \(t=0\).
	
	\begin{theorem}\label{thm:quotient-interior}
		If the causal Cauchy data of \(u_1\) and \(u_2\) agree on \(\partial K\) up to \(T\), then
		\begin{equation}\label{eq:interior}
			\left\lVert
			\frac{f_1}{c_1^2} - \frac{f_2}{c_2^2}
			\right\rVert_{H^r(\Omega)}
			\leq
			C\left\lVert
			c_1^{-2}u_1(T) - c_2^{-2}u_2(T)
			\right\rVert_{L^2(K)}^{(s-r)/(s+1/2)}.
		\end{equation}
		In particular, \(f_1/c_1^2 = f_2/c_2^2\) in \(\Omega\) whenever the weighted terminal discrepancy vanishes in \(K\).
		The constant \(C\) depends only on \(n, r, s, \Omega, \varphi, M, K\).
	\end{theorem}

	\begin{remark}
		Theorems~\ref{thm:quotient} and~\ref{thm:quotient-interior} highlight how the stability modulus depends on the measurement geometry: equal outer Dirichlet traces on \(\Gamma\times(0,T)\) yield a logarithmic bound in terms of the \(L^2(\Omega)\) weighted terminal discrepancy, whereas equal causal Cauchy data on an interior cylinder \(\partial K\) up to \(T\) yield a H\"older-type bound in terms of the local \(L^2(K)\) discrepancy.
		Moreover, in both estimates the constant \(C\) is independent of the observation horizon \(T\) and of the sound-speed bounds, so any uniform decay of the terminal discrepancy immediately yields asymptotic recovery rates as \(T \to \infty\).
	\end{remark}

	Next, we obtain quantitative recovery rates in terms of the observation time alone, without any additional decay assumption on the wave field.
	The key observation is that equality of the measurements forces the harmonic moments of the weighted wave difference to remain constant throughout the observation interval.
	Analytic continuation in the Laplace variable then yields quantitative bounds on these moments in terms of \(T\).

	\begin{theorem}\label{thm:quotient-rates}
		Set \(\alpha_n=1\) for odd \(n\) and \(\alpha_n=1/2\) for even \(n\).
		Then for every \(T>0\),
		\[
		\left\lVert \frac{f_1}{c_1^2} - \frac{f_2}{c_2^2} \right\rVert_{H^r(\Omega)}
		\le \begin{cases}
			C{(1+T)}^{-\alpha_n(s-r)}, & \text{under the assumptions of Theorem~\ref{thm:quotient}}, \\
			C\mathrm{e}^{-\beta T^{\alpha_n}}, & \text{under the assumptions of Theorem~\ref{thm:quotient-interior}}.
		\end{cases}
		\]
		The constants \(C,\beta>0\) depend only on \(n,r,s,\Omega,\varphi,M,c_\pm\) and, in the second estimate, on \(K\).
	\end{theorem}

	\begin{remark}
		Additional decay estimates for the wave field can improve the rates in Theorem~\ref{thm:quotient-rates}.
		For example, suppose that \(\max_{j=1,2}\|u_j(T)\|_{L^2(D)}\le C\mathrm{e}^{-\lambda T^\theta}\) for some \(\lambda,\theta>0\), with \(D=\Omega\) and \(D=K\) in the outer and interior measurement settings, respectively.
		Then~\eqref{eq:outer} and~\eqref{eq:interior} give the respective bounds \(C(1+T)^{-\theta(s-r)}\) and \(C\mathrm{e}^{-\lambda T^\theta(s-r)/(s+1/2)}\), with constants also depending on the decay estimate.
		Both rates improve in order when \(\theta>\alpha_n\).
		Algebraic and logarithmic decay estimates yield no such improvement.
	\end{remark}

	We prove Theorems~\ref{thm:quotient} and~\ref{thm:quotient-interior} in Subsection~\ref{sec:quotient} and Theorem~\ref{thm:quotient-rates} in Subsection~\ref{subsec:decay-proofs}.

	\subsubsection{Joint recovery of the initial pressure and the sound speed}\label{subsec:joint-results}

	For joint recovery of \(f\) and \(c\), we allow both profiles in the product representation of \(f/c^2\) to be unknown and to vary between configurations.
	
	\begin{admissible}\label{ass:joint-tatpat}
		Set \(k = \lfloor n/2\rfloor + 1\) and fix \(M_0 > 0\).
		A configuration \((f,c)\) is admissible if \eqref{eq:qclass} holds for some \(G\in L^2(\mathbb{R}^{n-1})\) and \(\varphi\in L^2(\mathbb{R})\), and
		\begin{equation}\label{eq:joint-regularity}
			\lVert f \rVert_{H^{k+1}(\mathbb{R}^n)}
			+ \lVert c \rVert_{C^2(\overline{\Omega})}
			+ \lVert c \rVert_{W^{k-1,\infty}(\mathbb{R}^n)} \le M_0.
		\end{equation}
	\end{admissible}
	
	Under the regularity bound~\eqref{eq:joint-regularity}, the weak Dirichlet measurement~\eqref{eq:weak-observation} agrees with the ordinary spatial trace and belongs to \(L^2(\Gamma\times(0,T))\) for every \(T>0\).
	For joint recovery, a geometric condition is required on only one of the two metrics, which we take to be \(g=c_1^{-2}\,\mathrm{d}x^2\).

	\begin{theorem}\label{thm:fullpair}
		Let \((f_j,c_j)\), \(j=1,2\), satisfy Admissibility condition~\ref{ass:joint-tatpat}, and let \(u_j\) be the corresponding solutions of~\eqref{eq:wave}.
		Assume that for some \(r_0>0\),
		\begin{equation}\label{eq:joint-nondegeneracy}
			\max(|f_1|,|f_2|)\ge r_0
			\qquad\text{a.e.\ on }
			\{c_1\ne1\}\cup\{c_2\ne1\}.
		\end{equation}
		Suppose that the Riemannian metric \(g = c_1^{-2}\,\mathrm{d}x^2\) admits a function \(d_0 \in C^3(\overline{\Omega})\) such that, for some \(\lambda_0>0\),
		\begin{equation}\label{eq:joint-weight}
			\lVert d_0 \rVert_{C^3(\overline{\Omega})} \le M_0, \qquad
			\operatorname{Hess}_g d_0 \ge \lambda_0 g, \qquad
			|\nabla_g d_0|_g \ge \lambda_0
			\quad \text{on } \overline{\Omega}.
		\end{equation}
		Then there exist \(T_0,C>0\), depending only on \(n,\Omega,c_\pm,M_0,r_0,\lambda_0\), such that for every \(T\ge T_0\),
		\begin{equation}\label{eq:fullouter}
			\|f_1-f_2\|_{L^2(\Omega)}+\|c_1-c_2\|_{L^2(\Omega)}
			\le C\|\gamma u_1-\gamma u_2\|_{L^2(\Gamma\times(0,T))}.
		\end{equation}
	\end{theorem}

	A sufficient condition for~\eqref{eq:joint-nondegeneracy} is that each configuration satisfy \(|f_j|\ge r_0\) almost everywhere on \(\{c_j\ne1\}\), \(j=1,2\).
	For uniqueness, the geometric condition~\eqref{eq:joint-weight} gives an explicit sufficient observation time.

	\begin{theorem}\label{thm:fullpair-unique}
		Let \((f_j,c_j)\) and \(u_j\), \(j=1,2\), and \(d_0\) be as in Theorem~\ref{thm:fullpair}.
		If the Dirichlet measurements agree on \(\Gamma\times(0,T)\) for
		\begin{equation}\label{eq:joint-unique-time}
			T>\sqrt{\kappa\bigl(\max_{\overline\Omega}d_0-\min_{\overline\Omega}d_0\bigr)},
			\qquad
			\kappa\coloneqq \max\left\{\frac{2}{\lambda_0},\frac{4(2M_0+1)}{\lambda_0^2}\right\},
		\end{equation}
		then \(f_1=f_2\) and \(c_1=c_2\) in \(\Omega\).
	\end{theorem}
	
	Since \(\lVert d_0\rVert_{C^3(\overline\Omega)}\le M_0\), the uniform condition \(T>\sqrt{2\kappa M_0}\) suffices.
	Theorems~\ref{thm:fullpair} and~\ref{thm:fullpair-unique} are proved in Subsection~\ref{sec:carleman}.
	
	\subsection{The general hyperbolic equation}\label{subsec:general-hyperbolic-results}
	
	We now consider
	\begin{equation}\label{eq:intro-general-wave}
		c^{-2}\partial_t^2 u-\nabla\cdot(\sigma\nabla u)=0
		\qquad\text{in }\mathbb{R}^n\times(0,\infty),
	\end{equation}
	with initial conditions \(u(\cdot,0)=f\) and \(\partial_t u(\cdot,0)=h\).
	The baseline assumptions for this model are that \(f,h\in L^2(\mathbb{R}^n)\) and \(c,\sigma\in L^\infty(\mathbb{R}^n)\) are real-valued, with \(0<c_-\le c\le c_+<\infty\) and \(0<\sigma_-\le\sigma\le\sigma_+<\infty\) almost everywhere, and that
	\[
	\operatorname{supp} f\cup\operatorname{supp} h
	\cup\operatorname{supp}(c-1)\cup\operatorname{supp}(\sigma-1)
	\subseteq\overline\Omega.
	\]
	The recovery results below impose additional structure on the domain and the unknowns.
	Write \(x = (x', x'', x_{n-1}, x_n)\), where \(x' \in \mathbb{R}^m\) and \(x'' \in \mathbb{R}^{n-m-2}\) for a fixed integer \(1 \le m \le n-2\).
	Let \(\Omega \subset \mathbb{R}^n\) be a bounded Lipschitz domain of the product form
	\[
	\Omega=Q'\times Q''\times(a_{n-1},b_{n-1})\times(a_n,b_n),
	\]
	where \(Q'\subset\mathbb{R}^m\) and \(Q''\subset\mathbb{R}^{n-m-2}\) are bounded Lipschitz domains, and \(a_j<b_j\) for \(j=n-1,n\).
	We fix two adjacent open faces of \(\Gamma\):
	\[
	S_{n-1}=Q'\times Q''\times\{b_{n-1}\}\times(a_n,b_n), \qquad
	S_n=Q'\times Q''\times(a_{n-1},b_{n-1})\times\{b_n\}.
	\]
	When \(m = n-2\), the \(x''\) block is absent and \(Q''\) is interpreted as a singleton of measure one.
	
	\begin{admissible}\label{ass:general-structure}
		For a.e. \(x \in \mathbb{R}^n\),
		\[
		\begin{alignedat}{2}
			f(x) &= f_0(x'', x_{n-1})\chi_\Omega(x), \qquad
			& h(x) &= h_0(x', x'')\chi_\Omega(x), \\
			\sigma(x) &= 1 + \bigl(\sigma_0(x') - 1\bigr)\chi_\Omega(x),
		\end{alignedat}
		\]
		for some profiles \(f_0, h_0, \sigma_0\), where \(\chi_\Omega\) is the characteristic function of \(\Omega\).
		Assume also that \(\operatorname{supp}(c - 1) \subset K\) for a fixed bounded Lipschitz domain \(K \Subset \Omega\).
		
		Moreover, assume that the restrictions \(f|_\Omega\) and \(h|_\Omega\) are locally \(C^3\) up to the open faces \(S_{n-1}\) and \(S_n\), that \(\sigma_0 \in W^{2,\infty}(Q')\), and that the interior one-sided derivative of \(f_0\) on \(S_{n-1}\) satisfies \(\partial_{x_{n-1}} f_0(\cdot, b_{n-1}) \in L^2(Q'')\) with
		\begin{equation}\label{eq:nondegeneracy}
			\partial_{x_{n-1}} f_0(\cdot, b_{n-1}) \neq 0 \qquad \text{in } L^2(Q''),
		\end{equation}
		which reduces to \(\partial_{x_{n-1}} f_0(b_{n-1}) \neq 0\) when \(m = n-2\).
	\end{admissible}

	When \(m=n-2\), the profiles \(f_0\) and \(h_0\) depend only on \(x_{n-1}\) and \(x'\), respectively.
	In particular, when \(n=3\) (and hence \(m=1\)), the profiles of \(f,h,\sigma\) have the same coordinate dependence as in~\cite{chen2026determining}, while \(c\) may depend on all spatial variables.

	We specify the observed portions of the two faces.
	Let \(P'\subseteq Q'\) be measurable with positive measure and let \(0<\delta\le b_{n-1}-a_{n-1}\).
	Set
	\[
	Y=Q''\times(a_{n-1},b_{n-1}),\qquad
	Y_\delta=Q''\times(b_{n-1}-\delta,b_{n-1}).
	\]
	On the top face \(S_n\) we observe
	\begin{equation}\label{eq:top-observation}
		\Sigma_n=\bigl((P'\times Y)\cup(Q'\times Y_\delta)\bigr)\times\{b_n\}.
	\end{equation}
	On the adjacent face we observe a measurable set \(\Sigma_{n-1}\subseteq S_{n-1}\).
	For each configuration write \(\psi_j(x'')=\partial_{x_{n-1}}f_{0,j}(x'',b_{n-1})\), where \(f_{0,j}\) is its initial displacement profile.
	
	\begin{theorem}\label{thm:general-hyperbolic-faces}
		Let \((f_j, h_j, c_j, \sigma_j)\) (\(j = 1, 2\)) satisfy Admissibility condition~\ref{ass:general-structure}, and let \(u_j\) be the corresponding mild solutions of~\eqref{eq:intro-general-wave}.
		Suppose that
		\begin{equation}\label{eq:side-observation}
			\int_{\Sigma_{n-1}}|\psi_1(x'')|^2\,\mathrm{d}S>0.
		\end{equation}
		Let \(\Sigma=\Sigma_n\cup\Sigma_{n-1}\), with \(\Sigma_n\) as in~\eqref{eq:top-observation}.
		If the weak Dirichlet measurements~\eqref{eq:weak-observation} agree in \(\mathcal{D}'((0,T);L^2(\Sigma))\) for some \(T>0\), then
		\[
		f_1 = f_2, \qquad h_1 = h_2, \qquad \sigma_1 = \sigma_2 \qquad \text{a.e. in } \mathbb{R}^n.
		\]
	\end{theorem}

	For example, \(\Sigma_{n-1}=P'\times Q''\times\{b_{n-1}\}\times I_n\) satisfies~\eqref{eq:side-observation} for every nonempty open interval \(I_n\subseteq(a_n,b_n)\) by~\eqref{eq:nondegeneracy}.
	Thus both observed portions can be chosen in advance with arbitrarily small surface measure.
	When \(m=n-2\), any measurable subset of \(S_{n-1}\) of positive surface measure suffices.

	\begin{admissible}\label{ass:general-c}
		Let \((f,h,c,\sigma)\) satisfy Admissibility condition~\ref{ass:general-structure} and set \(k=\lfloor n/2\rfloor+1\).
		Assume that
		\[
		c\in W^{k+3,\infty}(\Omega),\qquad \sigma\in W^{k+4,\infty}(\Omega),
		\]
		and that for some open set \(U\) with \(K\Subset U\Subset\Omega\),
		\[
		f\in H^{k+3}(U),\qquad h\in H^{k+2}(U).
		\]
		These assumptions allow jumps of \(f,h,\sigma\) across \(\Gamma\).
	\end{admissible}

	For the recovery of \(c\), we need a geometric condition for one of the two configurations.
	
	\begin{theorem}\label{thm:general-hyperbolic}
		Let \((f_j, h_j, c_j, \sigma_j)\) (\(j = 1, 2\)) satisfy Admissibility condition~\ref{ass:general-c}, and let \(u_j\) be the corresponding mild solutions of~\eqref{eq:intro-general-wave}.
		Suppose that for some \(r_0>0\),
		\begin{equation}\label{eq:c-nondegeneracy}
			\bigl|\nabla\cdot(\sigma_1\nabla f_1)\bigr|\ge r_0 \qquad \text{a.e.\ in }
			D_{12}\coloneqq\{x\in K:c_1(x)\ne c_2(x)\}.
		\end{equation}
		Assume that \(g={(c_1^2\sigma_1)}^{-1}\,\mathrm{d}x^2\) admits a function \(d_0\in C^3(\overline\Omega)\) such that, for some \(M_0,\lambda_0>0\),
		\begin{equation}\label{eq:c-convexity}
			\|d_0\|_{C^3(\overline\Omega)}\le M_0,\qquad
			\operatorname{Hess}_g d_0\ge\lambda_0 g,\qquad
			m_0(x)\coloneqq|\nabla_g d_0(x)|_g\ge\lambda_0\quad(x\in\overline\Omega).
		\end{equation}
		Write \(d_{\max}^0=\max_{\overline\Omega}d_0\) and define
		\begin{equation}\label{eq:c-observation-time}
			\ell_0(x)=\frac{\sqrt{{m_0(x)}^2+2\lambda_0(d_{\max}^0-d_0(x))}-m_0(x)}{\lambda_0},
			\qquad L_K=\max_{\overline K}\ell_0.
		\end{equation}
		If their weak Dirichlet measurements~\eqref{eq:weak-observation} agree on \(\Gamma\times(0,T)\) for some \(T\ge L_K\), then
		\[
		f_1 = f_2, \qquad h_1 = h_2, \qquad c_1 = c_2, \qquad \sigma_1 = \sigma_2 \qquad \text{a.e. in } \mathbb{R}^n.
		\]
	\end{theorem}
	
	Since \(m_0(x)\ge\lambda_0\) and \(d_{\max}^0-d_0(x)\le2M_0\), formula~\eqref{eq:c-observation-time} shows that the uniform condition \(T\ge\sqrt{1+4M_0/\lambda_0}-1\) suffices.
	Under Admissibility condition~\ref{ass:general-c}, \(\nabla\cdot(\sigma\nabla f)=\sigma_0(x')\Delta f_0(x'',x_{n-1})\) near \(\overline K\).
	A sufficient condition on each configuration separately is \(|\nabla\cdot(\sigma\nabla f)|\ge r_0\) almost everywhere on \(\{c\ne1\}\).
	Indeed, the data first determine \(\sigma\) and \(f\) by Theorem~\ref{thm:general-hyperbolic-faces}, and \(D_{12}\subseteq\{c_1\ne1\}\cup\{c_2\ne1\}\).
	Theorems~\ref{thm:general-hyperbolic-faces} and~\ref{thm:general-hyperbolic} are proved in Section~\ref{sec:general-hyperbolic}.
	
	\subsection{The parabolic and Schr\"odinger equations}\label{subsec:continuation-results}
	
	The two equations below admit different observation sets in time.
	We begin with the parabolic equation
	\begin{equation}\label{eq:intro-heat}
		\mu^{-1}\partial_t u-\Delta u=0
		\qquad\text{in }\mathbb{R}^n\times(0,\infty),
	\end{equation}
	with initial condition \(u(\cdot,0)=f\).
	The baseline assumptions for this model are that \(f\in L^2(\mathbb{R}^n)\) and \(\mu\in L^\infty(\mathbb{R}^n)\) are real-valued, with \(0<\mu_-\le\mu\le\mu_+<\infty\) almost everywhere, and that
	\[
	\operatorname{supp} f\cup\operatorname{supp}(\mu-1)\subseteq\overline\Omega.
	\]
	
	\begin{theorem}\label{thm:parabolic}
		Let \((f_j, \mu_j)\) (\(j = 1, 2\)) satisfy the baseline assumptions for~\eqref{eq:intro-heat}, and let \(u_j\) be the corresponding mild solutions.
		Let \({(t_k)}_{k\ge1}\) be a sequence of distinct positive times satisfying
		\begin{equation}\label{eq:heat-sampling}
			\sum_{k=1}^\infty\frac{t_k}{1+t_k^2}=\infty.
		\end{equation}
		If \(\gamma u_1(t_k)=\gamma u_2(t_k)\) in \(H^{1/2}(\Gamma)\) for every \(k\), then
		\[
		\gamma u_1(t) = \gamma u_2(t) \quad \text{in } H^{1/2}(\Gamma), \qquad
		\partial_\nu u_1(t) = \partial_\nu u_2(t) \quad \text{in } L^2(\Gamma),
		\qquad t > 0.
		\]
		Here both traces are understood in the ordinary spatial sense, since \(u_j(t) \in H^2(\mathbb{R}^n)\) for each \(t > 0\), where \(\nu\) denotes the outward unit normal to \(\Omega\).
	\end{theorem}

	In particular, any set of times with an accumulation point in \((0,\infty)\) contains such a sequence.
	However, for every \(T>0\), the sampling times \(t_k=T/k\) also satisfy~\eqref{eq:heat-sampling}, although their only accumulation point is zero.

	We next consider the Schr\"odinger equation
	\begin{equation}\label{eq:intro-schrodinger}
		\mathrm{i}\partial_t u+\Delta u-Vu=0
		\qquad\text{in }\mathbb{R}^n\times(0,\infty),
	\end{equation}
	with initial condition \(u(\cdot,0)=f\).
	Here the baseline assumptions are that \(f\in L^2(\mathbb{R}^n)\) may be complex-valued, \(V\in L^\infty(\mathbb{R}^n)\) is real-valued, and
	\[
	\operatorname{supp} f\cup\operatorname{supp} V\subseteq\overline\Omega.
	\]
	
	\begin{theorem}\label{thm:schrodinger}
		Let \((f_j, V_j)\) (\(j = 1, 2\)) satisfy the baseline assumptions for~\eqref{eq:intro-schrodinger}, and let \(u_j\) be the corresponding mild solutions, extended to all real times by the respective unitary groups.
		Suppose that either of the following conditions holds.
		\begin{enumerate}[label=\textup{(\roman*)},leftmargin=*]
			\item The complex weak Dirichlet measurements~\eqref{eq:weak-observation} agree in \(\mathcal{D}'(\mathcal{I};H^{1/2}(\Gamma))\) for some nonempty open interval \(\mathcal{I}\subset(0,\infty)\).
			
			\item For some measurable set \(E\subset(0,\infty)\) of positive measure, \(\gamma(\int_s^t u_1(r)\,\mathrm{d}r)=\gamma(\int_s^t u_2(r)\,\mathrm{d}r)\) in \(H^{1/2}(\Gamma)\) for almost every \(s,t\in E\).
			
			\item \(f_1,f_2\in H^1(\mathbb{R}^n)\), and for some measurable set \(E\subset(0,\infty)\) of positive measure, \(\gamma u_1(t)=\gamma u_2(t)\) in \(H^{1/2}(\Gamma)\) for almost every \(t\in E\).
		\end{enumerate}
		Then the distributional Cauchy traces defined in Subsection~\ref{subsec:schrodinger} satisfy
		\[
		(\gamma u_1, \partial_\nu u_1) = (\gamma u_2, \partial_\nu u_2)
		\quad \text{in } \mathcal{D}'\bigl(\mathbb{R};H^{1/2}(\Gamma)\times L^2(\Gamma)\bigr).
		\]
	\end{theorem}
	
	Combining Theorems~\ref{thm:parabolic} and~\ref{thm:schrodinger} with the joint uniqueness results for full-time observations in~\cite[Theorems~2.9 and~2.10]{chen2026determining} yields the following recovery result in dimension three.
	
	\begin{corollary}\label{cor:other-evolutions-recovery}
		Let \(n = 3\).
		\begin{enumerate}[label=\textup{(\roman*)},leftmargin=*]
			\item Let \((f_j,\mu_j)\) (\(j=1,2\)) satisfy the baseline assumptions for~\eqref{eq:intro-heat}.
			Assume additionally that
			\[
			\operatorname{supp} f_j \cup \operatorname{supp}(\mu_j - 1) \Subset \Omega,
			\qquad j = 1, 2,
			\]
			and that all remaining hypotheses of~\cite[Theorem~2.9]{chen2026determining} hold.
			If their Dirichlet traces agree at each time in a sequence of distinct positive times satisfying~\eqref{eq:heat-sampling}, then
			\[
			f_1 = f_2 \quad \text{a.e. in } \Omega, \qquad
			\mu_1 = \mu_2 \quad \text{a.e. on } \operatorname{supp} f_1.
			\]
			\item Let \((f_j,V_j)\) (\(j=1,2\)) satisfy the baseline assumptions for~\eqref{eq:intro-schrodinger}.
			Assume additionally that
			\[
			\operatorname{supp} f_j \cup \operatorname{supp} V_j \Subset \Omega,
			\qquad j = 1, 2,
			\]
			and that all remaining hypotheses of~\cite[Theorem~2.10]{chen2026determining} hold.
			If any of the three observation conditions in Theorem~\ref{thm:schrodinger} holds, then
			\[
			f_1 = f_2 \quad \text{a.e. in } \Omega, \qquad
			V_1 = V_2 \quad \text{a.e. on } \operatorname{supp} f_1.
			\]
		\end{enumerate}
	\end{corollary}
	
	Theorems~\ref{thm:parabolic} and~\ref{thm:schrodinger}, together with Corollary~\ref{cor:other-evolutions-recovery}, are proved in Section~\ref{sec:parabolic}.
	
	\section{Forward problems and unique continuation}\label{sec:forward}
	
	In this section, we establish the well-posedness of the forward problems~\eqref{eq:intro-general-wave}, \eqref{eq:intro-heat}, and~\eqref{eq:intro-schrodinger} and justify the weak boundary measurement within a unified operator-theoretic framework. The forward analysis does not require the support assumptions imposed in Section~\ref{sec:mainresults}.
	
	Throughout, we work in complex Lebesgue and Sobolev spaces while keeping the medium coefficients real-valued.
	Given real-valued coefficients \(\rho,\sigma\in L^\infty(\mathbb{R}^n)\), each bounded above and below by positive constants, we set
	\[
	\mathcal{H}_\rho = L^2(\mathbb{R}^n; \rho\,\mathrm{d}x), \qquad
	\mathfrak{a}_\sigma(v,w) = \int_{\mathbb{R}^n} \sigma\nabla v \cdot \nabla\overline{w}\,\mathrm{d}x, \qquad
	D(\mathfrak{a}_\sigma) = H^1(\mathbb{R}^n).
	\]
	This densely defined, closed, nonnegative sesquilinear form on \(\mathcal{H}_\rho\) determines a nonnegative self-adjoint operator \(A_{\rho,\sigma}\) on \(\mathcal{H}_\rho\) with
	\[
	\begin{split}
		D(A_{\rho,\sigma}) &= \bigl\{ v \in H^1(\mathbb{R}^n) : \nabla\cdot(\sigma\nabla v) \in L^2(\mathbb{R}^n) \bigr\}, \\
		A_{\rho,\sigma}v &= -\rho^{-1}\nabla\cdot(\sigma\nabla v).
	\end{split}
	\]
	Its form domain satisfies \(D(A_{\rho,\sigma}^{1/2}) = H^1(\mathbb{R}^n)\) with equivalent graph norm, and when \(\sigma \equiv 1\) elliptic regularity (via the Fourier transform on \(\mathbb{R}^n\)) yields \(D(A_{\rho,1}) = H^2(\mathbb{R}^n)\) with equivalent graph norm.
	Because \(\rho\) and \(\sigma\) are real-valued, \(A_{\rho,\sigma}\) commutes with complex conjugation, so real-valued Borel functions of \(A_{\rho,\sigma}\) preserve real-valued data; in particular, the hyperbolic and parabolic evolutions below map real-valued initial data to real-valued solutions.
	
	For the hyperbolic model~\eqref{eq:intro-general-wave}, we set \(\rho = c^{-2}\) and abbreviate \(A = A_{\rho,\sigma}\).
	For the forward analysis, we allow a more general initial momentum \(p_0=\partial_t(\rho u)(0)\in H^{-1}(\mathbb{R}^n)\), with $f\in L^2(\mathbb{R}^n)$. The initial-velocity formulation in~\eqref{eq:intro-general-wave} corresponds to $p_0=\rho h$.
	Let \(\mathcal{H}_{-1}(A)\) denote the completion of \(\mathcal{H}_\rho\) with respect to the norm \(\lVert (I+A)^{-1/2}v \rVert_{\mathcal{H}_\rho}\), and identify \(H^{-1}(\mathbb{R}^n)\) with the anti-dual of \(H^1(\mathbb{R}^n)\).
	Since \(D((I+A)^{1/2}) = H^1(\mathbb{R}^n)\) with equivalent norms, the pairing
	\[
	\langle J_\rho v, \phi \rangle = \int_{\mathbb{R}^n} \rho v\overline{\phi}\,\mathrm{d}x,
	\qquad v \in \mathcal{H}_\rho, \quad \phi \in H^1(\mathbb{R}^n),
	\]
	extends by continuity to a linear isomorphism \(J_\rho\colon \mathcal{H}_{-1}(A) \to H^{-1}(\mathbb{R}^n)\).
	Given \((f, p_0) \in L^2(\mathbb{R}^n) \times H^{-1}(\mathbb{R}^n)\), we set \(v_0 = J_\rho^{-1}p_0 \in \mathcal{H}_{-1}(A)\) and define
	\[
	u(t) = \cos(tA^{1/2})f + \frac{\sin(tA^{1/2})}{A^{1/2}}v_0, \qquad t \ge 0,
	\]
	where \(\lambda^{-1/2}\sin(t\lambda^{1/2})\) (extended by \(t\) at \(\lambda = 0\)) defines a strongly continuous family of bounded operators from \(\mathcal{H}_{-1}(A)\) into \(\mathcal{H}_\rho\) on every bounded interval \([0,T]\).
	Accordingly,
	\[
	u \in C\bigl([0,\infty); \mathcal{H}_\rho\bigr) \cap C^1\bigl([0,\infty); \mathcal{H}_{-1}(A)\bigr),
	\qquad u(0) = f,
	\]
	and
	\[
	\partial_t(\rho u) = J_\rho\partial_t u \in C\bigl([0,\infty); H^{-1}(\mathbb{R}^n)\bigr),
	\qquad \partial_t(\rho u)(0) = p_0,
	\]
	depending continuously on \((f, p_0) \in L^2(\mathbb{R}^n) \times H^{-1}(\mathbb{R}^n)\) on each finite interval \([0,T]\).
	When \(p_0 = \rho h\) with \(h \in L^2(\mathbb{R}^n)\), one has \(v_0 = h\), recovering the initial-velocity formulation used in our hyperbolic recovery results; if in addition \(f \in H^1(\mathbb{R}^n)\), then \(u \in C([0,\infty); H^1(\mathbb{R}^n)) \cap C^1([0,\infty); L^2(\mathbb{R}^n))\).
	
	For the parabolic model~\eqref{eq:intro-heat}, abbreviating \(A_\mu=A_{\mu^{-1},1}\), the contraction semigroup \(\mathrm{e}^{-tA_\mu}\) defines \(u(t) = \mathrm{e}^{-tA_\mu}f\) for \(t \ge 0\).
	For the Schr\"odinger model~\eqref{eq:intro-schrodinger}, multiplication by the real-valued potential \(V \in L^\infty(\mathbb{R}^n)\) is a bounded symmetric perturbation of \(A_{1,1}\), so by the Kato--Rellich theorem
	\[
	H_V = A_{1,1} + V, \qquad
	D(H_V) = D(A_{1,1}),
	\]
	is self-adjoint and bounded below on \(L^2(\mathbb{R}^n)\), and the unitary group \(\mathrm{e}^{-\mathrm{i}tH_V}\) defines \(u(t) = \mathrm{e}^{-\mathrm{i}tH_V}f\) for \(t \ge 0\).
	In all three models, \(u \in C([0,\infty); L^2(\mathbb{R}^n))\) depends continuously on the initial data on every finite interval \([0,T]\).
	
	To connect these formulas with the Cauchy problems~\eqref{eq:intro-general-wave}, \eqref{eq:intro-heat}, and~\eqref{eq:intro-schrodinger} (including uniqueness) and to justify the weak trace~\eqref{eq:weak-observation}, consider the Bochner time primitive \(z(t) = \int_0^t u(s)\,\mathrm{d}s\).
	In the hyperbolic case, functional calculus gives
	\[
	z(t) = \frac{\sin(tA^{1/2})}{A^{1/2}}f + \frac{1-\cos(tA^{1/2})}{A}v_0, \qquad t \ge 0.
	\]
	Extending the quotients at \(\lambda = 0\) by \(t\) and \(t^2/2\), respectively, we have for every \(T > 0\) the uniform multiplier bound
	\[
	\sup_{\substack{0 \le t \le T \\ \lambda \ge 0}}
	\left( (1+\lambda)^{1/2}\left|\frac{\sin(t\sqrt{\lambda})}{\sqrt{\lambda}}\right|
	+ (1+\lambda)\left|\frac{1-\cos(t\sqrt{\lambda})}{\lambda}\right| \right) < \infty,
	\]
	which together with spectral dominated convergence yields \(z \in C([0,\infty); D((I+A)^{1/2})) = C([0,\infty); H^1(\mathbb{R}^n))\) with continuous dependence on \((f, p_0)\) on \([0,T]\).
	Moreover, \(\partial_t u(t) = v_0 - Az(t)\) in \(\mathcal{H}_{-1}(A)\), which under \(J_\rho\) yields the integrated weak momentum equation
	\begin{equation}\label{eq:forward-hyp-integrated}
		\partial_t(\rho u)(t) = p_0 + \nabla\cdot\bigl(\sigma\nabla z(t)\bigr)
		\qquad \text{in } H^{-1}(\mathbb{R}^n), \quad t \ge 0;
	\end{equation}
	differentiating~\eqref{eq:forward-hyp-integrated} in time shows that \(u\) solves~\eqref{eq:intro-general-wave} in \(\mathcal{D}'((0,\infty); H^{-1}(\mathbb{R}^n))\).
	When \(p_0 = \rho h\) with \(h \in L^2(\mathbb{R}^n)\), the twice-integrated field \(W(t) = \int_0^t (t-s)u(s)\,\mathrm{d}s = \int_0^t z(s)\,\mathrm{d}s\) further belongs to \(C([0,\infty); D(A_{\rho,\sigma}))\) and satisfies \(A_{\rho,\sigma}W(t) = f + th - u(t)\); in particular, \(W \in C([0,\infty); H^2(\mathbb{R}^n))\) whenever \(\sigma \equiv 1\), as used for the causal Cauchy traces in Subsubsection~\ref{subsec:quotient-results}.
	
	In the parabolic and Schr\"odinger cases, integrating the respective evolution operators in time shows that \(z \in C([0,\infty); L^2(\mathbb{R}^n))\) takes values in \(D(A_\mu)\) and \(D(H_V)\), respectively, and satisfies the integrated mild equations
	\begin{equation}\label{eq:forward-ps-integrated}
		A_\mu z(t) = f - u(t), \qquad
		H_Vz(t) = \mathrm{i}\bigl(u(t) - f\bigr),
		\qquad t \ge 0.
	\end{equation}
	Since \(u \in C([0,\infty); L^2(\mathbb{R}^n))\), it follows immediately that \(z\) is continuous in the graph norm of the respective generator domain, and depends continuously on \(f \in L^2(\mathbb{R}^n)\) on each \([0,T]\).
	In particular, \(z \in C([0,\infty); H^1(\mathbb{R}^n))\) in all three models, and \(z \in C([0,\infty); H^2(\mathbb{R}^n))\) for~\eqref{eq:intro-heat} and~\eqref{eq:intro-schrodinger}.
	
	Uniqueness of the mild solution \(u \in C([0,\infty); L^2(\mathbb{R}^n))\) solving~\eqref{eq:forward-hyp-integrated} (with \(u(0) = f\) and \(z \in C([0,\infty); H^1(\mathbb{R}^n))\)) or~\eqref{eq:forward-ps-integrated} follows directly from the equations for \(z\): if the initial data vanish, then in the hyperbolic case \(z \in C([0,T]; H^1(\mathbb{R}^n)) \cap C^1([0,T]; L^2(\mathbb{R}^n))\) is a finite-energy weak solution of~\eqref{eq:intro-general-wave} with \(z(0) = \partial_t z(0) = 0\), while in the parabolic and Schr\"odinger cases \(z \in C^1([0,\infty); L^2(\mathbb{R}^n))\) solves \(\partial_t z + A_\mu z = 0\) and \(\mathrm{i}\partial_t z - H_Vz = 0\) strongly in \(L^2(\mathbb{R}^n)\) with \(z(0) = 0\).
	In the latter two cases, taking the \(\mathcal{H}_{\mu^{-1}}\)- and \(L^2\)-inner products with \(z\) yields \(\frac{\mathrm{d}}{\mathrm{d}t}\lVert z(t) \rVert_{\mathcal{H}_{\mu^{-1}}}^2 \le 0\) and \(\frac{\mathrm{d}}{\mathrm{d}t}\lVert z(t) \rVert_{L^2(\mathbb{R}^n)}^2 = 0\), respectively, and in all three cases energy uniqueness forces \(z \equiv 0\) and hence \(u = \partial_t z \equiv 0\).
	
	Finally, since \(z \in C([0,\infty); H^1(\mathbb{R}^n))\), the spatial trace \(\gamma z\) belongs to \(C([0,\infty); H^{1/2}(\Gamma))\).
	For every \(T>0\), we define the passive Dirichlet measurement introduced in Subsection~\ref{subsec:intro-setup} by
	\begin{equation}\label{eq:weak-observation}
	\mathcal{M}_T=\gamma u
    =\partial_t(\gamma z)
    \in\mathcal{D}'((0,T);H^{1/2}(\Gamma)).
	\end{equation}
	For a measurable observation set \(\Gamma_0\subseteq\Gamma\), we compose \(\mathcal{M}_T\) with the bounded restriction \(H^{1/2}(\Gamma)\to L^2(\Gamma_0)\).
	For every \(\eta \in C_c^\infty(0,T)\), integration by parts in Bochner spaces gives
	\[
	\langle \mathcal{M}_T, \eta \rangle
	= -\int_0^T \gamma z(t)\eta'(t)\,\mathrm{d}t
	= \gamma\left(\int_0^T u(t)\eta(t)\,\mathrm{d}t\right),
	\]
	defining a continuous linear map from the initial-data space into \(\mathcal{D}'((0,T); H^{1/2}(\Gamma))\) (and likewise into \(\mathcal{D}'((0,\infty); H^{1/2}(\Gamma))\) for \(\mathcal{M}_\infty\)).
	Whenever \(u \in L^1_{\mathrm{loc}}((0,T); H^1(\mathbb{R}^n))\), boundedness of \(\gamma\colon H^1(\mathbb{R}^n) \to H^{1/2}(\Gamma)\) allows commuting \(\gamma\) with the Bochner integral, showing that \(\mathcal{M}_T\) agrees with the ordinary pointwise-in-time spatial trace \(\gamma u(t)\).
	In particular, for~\eqref{eq:intro-heat}, analyticity of the heat semigroup yields \(u \in C^\infty((0,\infty); D(A_\mu)) \subset C^\infty((0,\infty); H^1(\mathbb{R}^n))\), so \(\mathcal{M}_T\) coincides with the classical spatial trace on \((0,T)\).

	We conclude this section with two results for the hyperbolic equation that will be used in Sections~\ref{sec:tatpat-recovery} and~\ref{sec:general-hyperbolic}.
	The first establishes exterior vanishing from equal boundary measurements, and the second propagates this vanishing along paths by unique continuation.

	\begin{lemma}\label{lem:exterior-vanishing}
		For \(j=1,2\), let \(u_j\) be the mild solution of~\eqref{eq:intro-general-wave} under the baseline initial-data, coefficient, and support assumptions stated after~\eqref{eq:intro-general-wave}, and let \(z_j\) be its time primitive.
		Let \(\Gamma_0\subseteq\Gamma\) be measurable.
		If \(\gamma u_1=\gamma u_2\) on \(\Gamma_0\times(0,T)\), then \(\gamma(z_1-z_2)=0\) on \(\Gamma_0\times[0,T]\).
		If \(\Gamma_0=\Gamma\), then \(z_1=z_2\) and \(u_1=u_2\) in \(\Omega_{\mathrm{e}}\times[0,T]\).
	\end{lemma}
	
	\begin{proof}
		Set \(Z=z_1-z_2\).
		The continuous \(L^2(\Gamma_0)\)-valued function \(\gamma Z|_{\Gamma_0}\) has zero distributional time derivative on \((0,T)\) and vanishes at \(t=0\).
		It therefore vanishes throughout \([0,T]\).
		When \(\Gamma_0=\Gamma\), the background coefficients and support assumptions, together with~\eqref{eq:forward-hyp-integrated}, give \(Z_{tt}-\Delta Z=0\) with zero initial data and homogeneous Dirichlet trace.
		
		For \(0<\tau<T\), define \(\phi_\tau(t)=\int_t^\tau Z(s)\,\mathrm{d}s\) for \(0\le t\le\tau\) and \(\phi_\tau(t)=0\) for \(\tau<t\le T\).
		Then \(\phi_\tau\in H^1(0,T;H^1_0(\Omega_{\mathrm{e}}))\) vanishes at \(t=T\).
		Integrating by parts in time using \(Z_t\in C([0,T];L^2(\Omega_{\mathrm{e}}))\) and \(Z_{tt}=\Delta Z\in C([0,T];H^{-1}(\Omega_{\mathrm{e}}))\) gives
		\[
		-\int_0^T (Z_t,\partial_t\phi_\tau)_{L^2(\Omega_{\mathrm{e}})}\,\mathrm{d}t
		+\int_0^T (\nabla Z,\nabla\phi_\tau)_{L^2(\Omega_{\mathrm{e}})}\,\mathrm{d}t
		=(Z_t(0),\phi_\tau(0))_{L^2(\Omega_{\mathrm{e}})}=0.
		\]
		Taking real parts and using \(Z(0)=0\) yields
		\[
		0=\frac12\|Z(\tau)\|_{L^2(\Omega_{\mathrm{e}})}^2
		+\frac12\left\|\nabla\int_0^\tau Z(s)\,\mathrm{d}s\right\|_{L^2(\Omega_{\mathrm{e}})}^2.
		\]
		Hence \(Z=0\) and \(u_1-u_2=Z_t=0\) in \(\Omega_{\mathrm{e}}\times(0,T)\), by continuity.
	\end{proof}
	
	\begin{lemma}\label{lem:path-uc}
		Let \(\mathcal{U}\subset\mathbb{R}^n\) be open, let \(c,\sigma\in C^{4,1}_{\mathrm{loc}}(\mathcal{U})\) be positive, and set \(g=(c^2\sigma)^{-1}\,\mathrm{d}x^2\) and \(P=\partial_t^2-c^2\nabla\cdot(\sigma\nabla)\).
		Let \(Z\in H^1_{\mathrm{loc}}(\mathcal{U}\times(t_0-L,t_0+L))\) solve \(PZ=0\) in \(\mathcal{U}\times(t_0-L,t_0+L)\) and vanish on \(\mathcal{O}\times(t_0-L,t_0+L)\) for some nonempty open set \(\mathcal{O}\subset\mathcal{U}\).
		If a point \(x\in\mathcal{U}\) can be joined to \(\mathcal{O}\) by a smooth embedded path in \(\mathcal{U}\) of \(g\)-length \(\ell<L\), then \(Z\) vanishes in a neighborhood of \((x,t_0)\).
	\end{lemma}
	
	\begin{proof}
		By time translation we may set \(t_0=0\).
		Parametrizing the path by \(g\)-arc length \(l\in[0,\ell]\) and equipping it with an orthogonal transverse frame produces \(C^3\) tube coordinates \((w,l)\) in a neighborhood of the path, in which the inverse metric has the block form
		\[
		\begin{pmatrix} A(w,l) & b(w,l) \\ b(w,l)^T & q(w,l) \end{pmatrix},
		\qquad b(0,l)=0,\quad q(0,l)=1,
		\]
		with \(A\) positive definite, \(C^1\) principal coefficients, and continuous lower-order coefficients.\linebreak
		Choose \(\ell<t_1<L\), \(1<\alpha<t_1/\ell\), and a smooth even function \(\zeta\) on \([-1,1]\) with \(\zeta(0)=1\), \(\zeta(\pm 1)=0\), \(\zeta\ge 0\), and \(|\zeta'|\le\alpha\).
		On a sufficiently narrow tube of radius \(b_0\), the level surfaces
		\[
		\psi_\theta(t,w,l)=\theta\ell\zeta\Bigl(\sqrt{|w|^2/b_0^2+t^2/t_1^2}\Bigr)-l=0,
		\qquad 0\le\theta\le 1,\quad \frac{|w|^2}{b_0^2}+\frac{t^2}{t_1^2}\le 1,
		\]
		satisfy \(|\partial_t\psi_\theta|\le\alpha\ell/t_1<1\) and \(\partial_l\psi_\theta=-1\), while the spatial quadratic form is bounded below by \(q-b^T A^{-1}b\to 1\) as \(b_0\downarrow 0\).
		Hence these surfaces are noncharacteristic \(C^{2,\alpha_0}\) hypersurfaces in the original coordinates for any \(0<\alpha_0<1\), with side boundary at \(l=0\) inside \(\mathcal{O}\).
		Applying local unique continuation across noncharacteristic \(C^{2,\alpha_0}\) hypersurfaces~\cite[Theorem~2.3 and Lemma~2.6]{bosi2016stability} along the compact family \(\{\psi_\theta=0\}_{0\le\theta\le 1}\) (as in~\cite[Theorem~3.21 and Lemma~3.22]{laurent2026lectures}) yields vanishing of \(Z\) near \((t,w,l)=(0,0,\ell)\).
	\end{proof}

	\section{Finite-time recovery for the acoustic wave equation}\label{sec:tatpat-recovery}
	
	\subsection{Finite-time integral identities}\label{sec:finiteinformation}
	
	Whereas the full-time identity in~\cite[Lemma~4.1]{chen2026determining} uses exponentially decaying temporal test functions so that terminal pairings vanish as \(t\to\infty\), integrating~\eqref{eq:wave} twice in time yields a finite-time identity retaining the weighted displacement at any given time \(t\).
	
	By Section~\ref{sec:forward} with \(\rho=c^{-2}\), \(\sigma\equiv 1\), and \(p_0=0\),  the operator \(A_c\coloneqq A_{c^{-2},1}=-c^2\Delta\) is self-adjoint on \(L^2(\mathbb{R}^n;c^{-2}\,\mathrm{d}x)\). 
	For \(f\in L^2(\mathbb{R}^n)\), the mild solution \(u(t)=\cos(tA_c^{1/2})f\) has first time primitive \(z(t)=A_c^{-1/2}\sin(tA_c^{1/2})f\in C([0,T];H^1(\mathbb{R}^n))\cap C^1([0,T];L^2(\mathbb{R}^n))\) and second time primitive
	\begin{equation}\label{eq:tatpat-primitive}
		W(t)=\int_0^t(t-s)u(s)\,\mathrm{d}s\in C\bigl([0,T];H^2(\mathbb{R}^n)\bigr),
		\qquad
		-\Delta W(t)=c^{-2}\bigl(f-u(t)\bigr).
	\end{equation}
	
	Let \(D\subset\mathbb{R}^n\) be a bounded Lipschitz domain with outward unit normal \(\nu_D\).
	By the trace theorem, \(\gamma W\in C^1([0,T];H^{1/2}(\partial D))\) and \(\partial_{\nu_D}W=\nu_D\cdot\gamma\nabla W\in C([0,T];L^2(\partial D))\).
	Extending \(W\) by zero for \(t<0\), we define the causal traces on \((-\infty,T)\) by
	\begin{equation}\label{eq:tatpat-causal-traces}
		\gamma u=\partial_t^2(\gamma W),
		\qquad
		\partial_{\nu_D}u=\partial_t^2(\partial_{\nu_D}W),
	\end{equation}
	as distributions valued in \(H^{1/2}(\partial D)\) and \(L^2(\partial D)\), respectively.
	When \(D=\Omega\), the first agrees with the passive Dirichlet measurement \(\partial_t(\gamma z)\) on \((0,T)\), and we write \(\nu=\nu_\Omega\) on \(\Gamma\).
	Equality of the causal Cauchy data up to \(T\) means equality in~\eqref{eq:tatpat-causal-traces} on \((-\infty,T)\) (including \(t=0\)), which is equivalent to equality of both traces of \(W\) on \([0,T]\), since a distribution with zero second derivative is affine in time and the primitives vanish for \(t<0\).
	
	For a bounded Lipschitz domain \(D\), let \(P_D\) denote the orthogonal projection in complex \(L^2(D)\) onto the closed linear span of the restrictions to \(D\) of functions harmonic near \(\overline D\). We suppress the restriction to \(D\) when applying \(P_D\). Throughout this section, we write
	\[
	\rho_j=c_j^{-2},\qquad q_j=\rho_j f_j,\qquad D_q=q_1-q_2.
	\]
	
	\begin{lemma}\label{lem:testidentity}
		Let \(u_j\) (\(j=1,2\)) be mild solutions of~\eqref{eq:wave}, with second time primitives \(W_j\) in~\eqref{eq:tatpat-primitive}.
		For any bounded Lipschitz domain \(D\), any function \(v\) harmonic near \(\overline{D}\), and any \(t\ge 0\),
		\begin{equation}\label{eq:weighted-terminal-identity-unequal}
			\begin{aligned}
				\int_D D_q v\,\mathrm{d}x
				={}&\int_D \bigl(\rho_1 u_1(t)-\rho_2u_2(t)\bigr)v\,\mathrm{d}x\\
				&+\int_{\partial D}
				\bigl[\gamma(W_1(t)-W_2(t))\,\partial_{\nu_D}v
				-(\gamma v)\,\partial_{\nu_D}(W_1(t)-W_2(t))\bigr]\,\mathrm{d}S.
			\end{aligned}
		\end{equation}
		In particular, let \(T>0\) and suppose that either
		\begin{enumerate}[label=\textup{(\roman*)},leftmargin=*]
			\item \(D=\Omega\) and the Dirichlet measurements agree on \(\Gamma\times(0,T)\), or
			\item \(D\Subset\Omega\) and the causal Cauchy data agree on \(\partial D\) up to \(T\).
		\end{enumerate}
		Then
		\begin{equation}\label{eq:weighted-terminal-identity}
			P_D D_q = P_D\bigl(\rho_1 u_1(t)-\rho_2 u_2(t)\bigr), \qquad 0\le t\le T.
		\end{equation}
	\end{lemma}
	
	\begin{proof}
		Since \(W_1(t)-W_2(t)\in H^2(\mathbb{R}^n)\), Green's second identity on \(D\) together with~\eqref{eq:tatpat-primitive} gives~\eqref{eq:weighted-terminal-identity-unequal}.
		In case~\textup{(i)}, Lemma~\ref{lem:exterior-vanishing} implies that \(W_1(t)-W_2(t)=0\) in \(\Omega_{\mathrm{e}}\) for \(0\le t\le T\). Its \(H^2(\mathbb{R}^n)\) regularity then ensures that both its Dirichlet and normal traces vanish on \(\Gamma\).
		In case~\textup{(ii)}, the same cancellation follows directly from the equality of the causal Cauchy data.
		Applying~\eqref{eq:weighted-terminal-identity-unequal} to the conjugates of harmonic test functions and invoking the definition of \(P_D\) yields~\eqref{eq:weighted-terminal-identity}.
	\end{proof}
	
	\begin{remark}\label{rem:unequaldata}
		For unequal data, the boundary term in~\eqref{eq:weighted-terminal-identity-unequal} is bounded by
		\[
		\|\gamma(W_1(T)-W_2(T))\|_{L^2(\partial D)}\|\partial_{\nu_D}v\|_{L^2(\partial D)}
		+\|\partial_{\nu_D}(W_1(T)-W_2(T))\|_{L^2(\partial D)}\|\gamma v\|_{L^2(\partial D)}.
		\]
		Bounding this by the Dirichlet discrepancy alone on \(\Gamma\) would require an exterior Dirichlet-to-Neumann estimate; when both causal Cauchy traces lie in \(L^2(0,T;L^2(\partial D))\), Cauchy--Schwarz against \(T-t\) introduces the factor \(\|T-t\|_{L^2(0,T)}=T^{3/2}/\sqrt{3}\).
	\end{remark}
	
	\subsection{Recovering \texorpdfstring{\(f/c^2\)}{f/c2} from harmonic moments}\label{sec:quotient}
	
	Under Admissibility condition~\ref{ass:quotient-structure}, the support condition \(\operatorname{supp} f\subseteq\overline{\Omega}\) and \(\varphi\neq 0\) imply by Fubini's theorem that \(G=0\) a.e.\ outside the transverse projection of \(\overline{\Omega}\) in \((-\pi,\pi)^{n-1}\).
	A smooth cutoff supported in \((-\pi,\pi)^{n-1}\) and equal to \(1\) on this projection yields a bounded zero extension of \(G\) to \(\mathbb{R}^{n-1}\), so for \(0\le r<s\) and \(\varphi\in H^r(\mathbb{R})\),
	\begin{equation}\label{eq:productregularity}
		\lVert G(x')\varphi(x_n)\rVert_{H^r(\mathbb{R}^n)}
		\le C\lVert G\rVert_{H^r(\mathbb{T}^{n-1})},
	\end{equation}
	where \(C\) depends only on \(n,\Omega,r,\|\varphi\|_{H^r(\mathbb{R})}\).
	We use the Fourier normalization
	\[
	\widehat{G}(m)
	=\frac{1}{(2\pi)^{n-1}}\int_{(-\pi,\pi)^{n-1}} G(x')\mathrm{e}^{-\mathrm{i}m\cdot x'}\,\mathrm{d}x',
	\qquad m\in\mathbb{Z}^{n-1},
	\]
	and the harmonic test functions
	\begin{equation}\label{eq:harmonicmode}
		v_m(x)=\mathrm{e}^{-\mathrm{i}m\cdot x'}\mathrm{e}^{-|m|x_n},
		\qquad m\in\mathbb{Z}^{n-1}.
	\end{equation}
	
	\begin{lemma}\label{lem:harmonicbounds}
		Suppose that \((f_j,c_j)\), \(j=1,2\), satisfy Admissibility condition~\ref{ass:quotient-structure} with a common longitudinal profile \(\varphi\in H^r(\mathbb R)\), where \(0\leq r<s\). Then
		\begin{equation}\label{eq:harmonic-outer}
			\|D_q\|_{H^r(\Omega)} \le C\left[\log\left(\mathrm{e}+\frac{C}{\|P_\Omega D_q\|_{L^2(\Omega)}}\right)\right]^{-(s-r)},
		\end{equation}
		where the right-hand side is understood to vanish if \(P_\Omega D_q=0\).
		Moreover, for an interior cylinder \(K\) as in Theorem~\ref{thm:quotient-interior},
		\begin{equation}\label{eq:harmonic-inner}
			\|D_q\|_{H^r(\Omega)} \le C\|P_K D_q\|_{L^2(K)}^{(s-r)/(s+1/2)}.
		\end{equation}
		The constants depend only on \(n,r,s,\Omega,\varphi,M\) and, in~\eqref{eq:harmonic-inner}, on \(K\).
	\end{lemma}
	
	\begin{proof}
		By Admissibility condition~\ref{ass:quotient-structure}, we write
		\[
		D_q(x',x_n)=G(x')\varphi(x_n)
		\quad\text{for a.e. }(x',x_n)\in(-\pi,\pi)^n,
		\]
		where \(G\in H^s(\mathbb T^{n-1})\) satisfies \(\|G\|_{H^s(\mathbb T^{n-1})}\leq 2M\).
		For \(D=\Omega\), set \(I=(\inf_\Omega x_n,\sup_\Omega x_n)\) and \(d=|I|\), while for \(D=K\), set \(I=J\) and \(d=0\).

		Testing \(P_D D_q\) against \(v_m\) gives
		\[
		\int_D (P_D D_q)v_m\,\mathrm{d}x
		=\int_D D_qv_m\,\mathrm{d}x
		=(2\pi)^{n-1}\widehat{G}(m)\int_I\varphi(t)e^{-|m|t}\,\mathrm{d}t.
		\]
		Extending $P_D D_q$ by zero to $\mathbb T^{n-1}\times I$ and using the orthogonality of the functions $\overline{v_m}$ on this cylinder, Bessel's inequality yields
		\begin{equation}\label{eq:bessel-harmonic}
			(2\pi)^{n-1}\sum_{m\in\mathbb Z^{n-1}} \frac{|\widehat{G}(m)|^2\left(\int_I\varphi(t)\mathrm{e}^{-|m|t}\,\mathrm{d}t\right)^2}{\int_I\mathrm{e}^{-2|m|t}\,\mathrm{d}t}
			= \sum_{m\in\mathbb Z^{n-1}} \frac{|\langle P_D D_q, \overline{v_m}\rangle|^2}{\|v_m\|_{L^2(\mathbb T^{n-1}\times I)}^2}
			\le \|P_D D_q\|_{L^2(D)}^2.
		\end{equation}
		Then it remains to estimate the coefficients of \(|\widehat{G}(m)|^2\).
		For \(D=\Omega\), we may assume that \(G\not\equiv0\), so that the support conditions on \(f_j\) and~\eqref{eq:qclass} imply that \(\int_I \varphi(t)\,\mathrm{d}t>0\). Thus
		\begin{align*}
			\int_I \varphi(t)\mathrm{e}^{-|m|t}\,\mathrm{d}t
			&\ge \mathrm{e}^{-|m|\sup_\Omega x_n} \int_I \varphi(t)\,\mathrm{d}t \\
			&= \|\varphi\|_{L^1(I)} \mathrm{e}^{-d|m|} \mathrm{e}^{-|m|\inf_\Omega x_n}
			\ge \frac{\|\varphi\|_{L^1(I)}}{|I|} \mathrm{e}^{-d|m|} \int_I \mathrm{e}^{-|m|t}\,\mathrm{d}t.
		\end{align*}
		For \(D=K\), the same estimate holds with equality since \(\varphi=1\) a.e. on \(I=J\) and \(d=0\).
		Moreover, direct integration gives, for \(m\ne 0\),
		\[
		\frac{\left(\int_I \mathrm{e}^{-|m|t}\,\mathrm{d}t\right)^2}{\int_I \mathrm{e}^{-2|m|t}\,\mathrm{d}t}
		=\frac{2}{|m|}\frac{1-\mathrm{e}^{-|m||I|}}{1+\mathrm{e}^{-|m||I|}}
		\ge C\langle m\rangle^{-1},
		\]
		where \(\langle m\rangle=(1+|m|^2)^{1/2}\).
		For \(m=0\), the ratio equals \(|I|\).
		Thus \eqref{eq:bessel-harmonic} implies
		\begin{equation}\label{eq:weighted-fourier}
			\sum_{m\in\mathbb Z^{n-1}}
			\langle m\rangle^{-1}e^{-2d|m|}
			|\widehat{G}(m)|^2
			\leq C\|P_D D_q\|_{L^2(D)}^2.
		\end{equation}
		If \(P_D D_q=0\), then \(G=0\) and the conclusion follows.
		Otherwise, splitting the Fourier sum at \(|m|=N\ge 1\) and using \eqref{eq:weighted-fourier} together with the \(H^s\) bound of \(G\), we obtain
		\begin{equation}\label{eq:harmonic-splitting}
			\|G\|_{H^r(\mathbb T^{n-1})}
			\le C\|P_D D_q\|_{L^2(D)} e^{dN}N^{r+1/2}+CN^{-(s-r)}.
		\end{equation}
		When \(\|P_D D_q\|_{L^2(D)}\) is sufficiently small, choose
		\[
		N=\begin{cases}
			-(2d)^{-1}\log\|P_\Omega D_q\|_{L^2(\Omega)}, & D=\Omega, \\[3pt]
			\|P_K D_q\|_{L^2(K)}^{-1/(s+1/2)}, & D=K.
		\end{cases}
		\]
		Hence~\eqref{eq:harmonic-splitting} and~\eqref{eq:productregularity} yield~\eqref{eq:harmonic-outer} and~\eqref{eq:harmonic-inner}, respectively.
		When \(\|P_D D_q\|_{L^2(D)}\) is larger, both estimates follow from the a priori \(H^s\) bound after increasing \(C\).
	\end{proof}
	
	\begin{proof}[Proof of Theorems~\ref{thm:quotient} and~\ref{thm:quotient-interior}]
		By Lemma~\ref{lem:testidentity} and the contraction property of \(P_D\),
		\[
		\|P_D D_q\|_{L^2(D)}
		=\|P_D(\rho_1u_1(T)-\rho_2u_2(T))\|_{L^2(D)}
		\le\|\rho_1u_1(T)-\rho_2u_2(T)\|_{L^2(D)}.
		\]
		Applying Lemma~\ref{lem:harmonicbounds} with \(D=\Omega\) and \(D=K\) yields~\eqref{eq:outer} and~\eqref{eq:interior}, respectively.
	\end{proof}
	
	\begin{remark}\label{rem:interiorstatus}
		Theorem~\ref{thm:quotient-interior} assumes equality of the causal Cauchy data on \(\partial K\) up to \(T\).
		Relating these interior data quantitatively to the outer Dirichlet measurements on \(\Gamma\times(0,T)\) would require additional assumptions on the coefficients in \(\Omega\setminus\overline{K}\) and a separate continuation argument.
	\end{remark}
	
	\subsection{Recovery rates without a wave decay assumption}\label{subsec:decay-proofs}

	Lemma~\ref{lem:harmonicbounds} reduces the recovery of the acoustic quotient to estimating its harmonic moments.
	While the terminal-field estimates follow immediately from Lemma~\ref{lem:testidentity}, the constancy of these moments throughout the observation interval allows us to bound them directly in terms of the observation time, without any decay assumption on the wave field.

	\begin{lemma}\label{lem:projected-moments}
		Let \((f_j,c_j)\), \(j=1,2\), satisfy the baseline assumptions for~\eqref{eq:wave} with common bounds \(c_\pm\).
		Suppose that either \textup{(i)} or \textup{(ii)} in Lemma~\ref{lem:testidentity} holds.
		Then, with \(\alpha_n\) as in Theorem~\ref{thm:quotient-rates},
		\begin{equation}\label{eq:projected-moment-rate}
			\|P_D D_q\|_{L^2(D)}
			\le C\mathrm{e}^{-\beta T^{\alpha_n}}\bigl(\|f_1\|_{L^2(\Omega)}+\|f_2\|_{L^2(\Omega)}\bigr),
		\end{equation}
		where \(C,\beta>0\) depend only on \(n,\Omega,c_\pm\).
	\end{lemma}

	\begin{proof}
		By homogeneity we may assume \(\|f_1\|_{L^2(\Omega)}+\|f_2\|_{L^2(\Omega)}=1\), the zero case being immediate.

		\smallskip
		\noindent\textbf{Step 1. A Laplace transform estimate.}
		For \(\operatorname{Re} p>0\), set
		\[
		U_j(p)=\int_0^\infty\mathrm{e}^{-pt}u_j(t)\,\mathrm{d}t,\qquad
		F(p)=P_D\bigl[D_q-p\bigl(\rho_1 U_1(p)-\rho_2 U_2(p)\bigr)\bigr].
		\]
		By the cosine representation in Section~\ref{sec:forward}, \(\sup_{t\ge0}\|u_j(t)\|_{L^2(\mathbb{R}^n)}\le C\|f_j\|_{L^2(\Omega)}\).
		Since \(p\int_0^\infty\mathrm{e}^{-pt}\,\mathrm{d}t=1\), the contribution of \([0,T]\) to \(F\) vanishes by~\eqref{eq:weighted-terminal-identity}.
		Thus
		\begin{equation}\label{eq:projected-laplace-tail}
			\|F(p)\|_{L^2(D)}
			\le C|p|\int_T^\infty\mathrm{e}^{-t\operatorname{Re}p}\,\mathrm{d}t
			=C\frac{|p|}{\operatorname{Re}p}\mathrm{e}^{-T\operatorname{Re}p}.
		\end{equation}

		\smallskip
		\noindent\textbf{Step 2. The resolvent near zero.}
		Let \(R_0(p)\) act on \(L^2(\Omega)\) by extension by zero, application of \({(-\Delta+p^2)}^{-1}\) on \(\mathbb{R}^n\), and restriction to \(\Omega\).
		Taking the Laplace transform of~\eqref{eq:wave} gives \((-\Delta+p^2\rho_j)U_j=pq_j\).
		Since \(q_j\) and \(\rho_j-1\) are supported in \(\overline\Omega\), it follows that
		\begin{equation}\label{eq:local-resolvent}
			pU_j(p)|_\Omega
			={\bigl[I+p^2R_0(p)(\rho_j-1)\bigr]}^{-1}p^2R_0(p)q_j
		\end{equation}
		whenever the indicated inverse exists, with \(\rho_j-1\) acting by multiplication.

		To see the behavior of \(R_0\) near zero, split the Fourier multiplier \({(|\xi|^2+p^2)}^{-1}\) at \(|\xi|=1\).
		On \(|\xi|\ge1\) a geometric series gives holomorphy in operator norm for \(|p|<1\).
		The remaining part has kernel
		\[
		\int_0^1\frac{r^{n-1}\mathcal{K}(r,x-y)}{r^2+p^2}\,\mathrm{d}r,\qquad
		\mathcal{K}(r,v)={(2\pi)}^{-n}\int_{\mathbb{S}^{n-1}}\mathrm{e}^{\mathrm{i}r v\cdot\theta}\,\mathrm{d}S_\theta.
		\]
		Since \(\mathcal{K}\) is even and entire in \(r\), its power series in \(r^2\) gives
		\[
		\mathcal{K}(r,v)=\mathcal{K}(\mathrm{i}p,v)+(r^2+p^2)L(r,p,v),
		\]
		where \(L\) is holomorphic in \(p\) and uniformly bounded for \(0\le r\le1\), \(|p|\le1/2\) and \(v\in\Omega-\Omega\).
		The integral involving \(L\) thus defines a bounded holomorphic operator since \(\Omega\) is bounded.
		The remaining scalar integral \(J_n(p)=\int_0^1 r^{n-1}{(r^2+p^2)}^{-1}\,\mathrm{d}r\) satisfies
		\[
		J_n=\frac{1}{n-2}-p^2J_{n-2}\quad(n\ge3),\qquad
		J_1=\frac{\pi/2-\arctan p}{p},\qquad
		J_2=\frac12\log(1+p^2)-\log p.
		\]
		These identities hold first for \(p>0\) and then by holomorphy for \(\operatorname{Re} p>0\), \(|p|<1/2\), with the logarithm real on the positive axis.
		Consequently, for \(n\ge3\) we have
		\begin{equation}\label{eq:free-resolvent-expansion}
			R_0(p)=
			\begin{cases}
				A(p),& n\text{ odd},\\
				A(p)+p^{n-2}B(p)\log p,& n\text{ even},
			\end{cases}
		\end{equation}
		where \(A,B\) are bounded holomorphic functions on a fixed disk about zero with values in \(\mathcal{L}(L^2(\Omega))\).

		\smallskip
		\noindent\textbf{Step 3. Continuation on the unit disk.}
		For \(|w|<1\) and a small fixed \(a>0\), set
		\[
		p(w)=
		\begin{cases}
			a(1-2w),& n\text{ odd},\\
			a\mathrm{e}^{-z}/(1+z),& n\text{ even},
		\end{cases}
		\qquad z=\frac{1+w}{1-w}.
		\]
		In even dimensions \(z\) lies in the right half-plane, so \(p(w)\) has the holomorphic logarithm
		\(l(w)=\log a-z-\log(1+z)\), real at \(w=0\).
		Since \(|1+z|\ge\max\{1,|z|\}\) and \(|\log(1+z)|\le |z|\) by integration along the segment from \(0\) to \(z\),
		\[
		|p(w)|^2(1+|l(w)|)\le C a^2(1+|\log a|)\mathrm{e}^{-2\operatorname{Re}z}.
		\]
		As \(n-2\ge2\) in even dimensions, the term \(p(w)^{n-2}B(p(w))l(w)\) in~\eqref{eq:free-resolvent-expansion} is uniformly bounded.
		Thus in both cases the continued \(R_0\) is bounded on the disk and \(|p(w)|\le3a\).
		Choosing \(a\) small in terms of \(n,\Omega,c_\pm\) gives
		\(\|p(w)^2 R_0(p(w))(\rho_j-1)\|\le1/2\).
		Substitution in~\eqref{eq:local-resolvent} and the Neumann series thus extend \(F(p(w))\) from a neighborhood of \(w=0\) to a bounded holomorphic function \(\widetilde F\) on the disk, with
		\begin{equation}\label{eq:moment-log-limit}
			\|\widetilde F(w)-P_D D_q\|_{L^2(D)}\le C|p(w)|^2.
		\end{equation}

		On \(|w|\le1/9\), we have \(\operatorname{Re}p(w)\ge7a/9\) in odd dimensions.
		In even dimensions \(|z-1|=2|w|/|1-w|\le1/4\), so \(|\operatorname{Im}l(w)|\le1/4+\arctan(1/7)<\pi/2\).
		Thus the logarithm agrees with the original branch there, and in both cases \(\operatorname{Re}p(w)\ge b>0\) on the smaller disk.
		By~\eqref{eq:projected-laplace-tail}, \(\|\widetilde F(w)\|_{L^2(D)}\le C\mathrm{e}^{-bT}\) there.
		For each continuous linear functional \(\Lambda\) of norm one on \(L^2(D)\), apply Hadamard's three-circles theorem to \(\Lambda(\widetilde F)\) with radii \(1/9<|w|<R<1\).
		Letting \(R\uparrow1\) and taking the supremum over \(\Lambda\) gives
		\begin{equation}\label{eq:moment-three-circles}
			\|\widetilde F(w)\|_{L^2(D)}
			\le C\exp\left(-bT\frac{\log(1/|w|)}{\log 9}\right),
			\qquad 1/9<|w|<1.
		\end{equation}

		In odd dimensions \(p(1/2)=0\), so~\eqref{eq:moment-log-limit} and~\eqref{eq:moment-three-circles} give~\eqref{eq:projected-moment-rate} directly.
		In even dimensions take \(w=(x-1)/(x+1)\) with \(x\ge2\).
		Then \(z=x\) and \(\log(1/w)\ge2/x\), whence
		\[
		\|P_D D_q\|_{L^2(D)}
		\le C\left(\mathrm{e}^{-2x}+\exp\left(-\frac{2bT}{x\log 9}\right)\right).
		\]
		Choosing \(x=\sqrt T\) for \(T\ge4\) and using the a priori bound on \(\|D_q\|_{L^2(\Omega)}\) for \(0<T<4\) completes the proof.
	\end{proof}

	\begin{proof}[Proof of Theorem~\ref{thm:quotient-rates}]
		Since \(\|f_j\|_{L^2(\Omega)}\le C\|\varphi\|_{L^2(\mathbb{R})}\) by~\eqref{eq:qclass}, Lemma~\ref{lem:projected-moments} gives \(\|P_D D_q\|_{L^2(D)}\le C\mathrm{e}^{-\beta_0 T^{\alpha_n}}\) for some \(\beta_0>0\).
		Substituting this estimate into Lemma~\ref{lem:harmonicbounds} yields the desired rates, since \(\log(\mathrm{e}+C\mathrm{e}^{\beta_0 T^{\alpha_n}})\ge C\max\{1,\beta_0 T^{\alpha_n}\}\ge C(1+T)^{\alpha_n}\).
	\end{proof}

	\begin{remark}[Comparison with local energy decay]\label{rem:decay-context}
		Bounds on the terminal displacement can also be obtained from local energy decay estimates applied to the time primitive \(z(t)=\int_0^t u(s)\,\mathrm{d}s\), since \(z_t=u\).
		Such estimates are available under various assumptions on the sound speed, ranging from logarithmic decay in the presence of trapping~\cite{jayasinghe2025logarithmic,shapiro2018local,vodev2020semiclassical} to exponential decay in odd dimensions and algebraic decay in even dimensions for smooth non-trapping media~\cite{finch2013transmission,hristova2009time}.

		Lemma~\ref{lem:projected-moments} yields faster asymptotic recovery rates than those obtained from logarithmic or algebraic decay of the terminal displacement, under only the baseline assumptions on the sound speed.
		Stronger information on the terminal field can still be useful.
		For example, finite-time extinction gives exact recovery of the quotient, as occurs for constant sound speed in odd dimensions by the strong Huygens principle~\cite{stefanov2009thermoacoustic}.
	\end{remark}

	\begin{remark}[Finite-time versus full-time recovery]
		Let $\mathcal A$ be a class of admissible acoustic configurations and suppose that the full-time measurement map $\mathcal M_\infty$ is injective on $\mathcal A$.
		If $(\mathcal A,d)$ is a compact metric space and each finite-time measurement map $\mathcal M_T$ is continuous, then
		\[
		\sup\{d(a,b): a,b\in\mathcal{A},\ \mathcal M_T(a)=\mathcal M_T(b)\}\to 0 \quad\text{as }T\to\infty.
		\]
		Indeed, the sets \(E_T=\{(a,b)\in\mathcal A^2: \mathcal M_T(a)=\mathcal M_T(b)\}\)	form a decreasing family of compact sets whose intersection is the diagonal of $\mathcal A^2$.
		The assertion follows by compactness.

		A stronger conclusion holds under temporal analyticity.
		Suppose that, for some common $T_*>0$, the difference between any two full Dirichlet records is real analytic on $(T_*,\infty)$ with values in $H^{1/2}(\Gamma)$.
		Then $\mathcal M_T$ is injective for every $T>T_*$, since equality of the records on $(T_*,T)$ extends to $(T_*,\infty)$ by analyticity.
		If all records share a common tail, including the case of a common extinction time, the conclusion also holds at $T=T_*$ by continuity of the time primitives of the Dirichlet traces.
		The role of temporal continuation in finite-time recovery will be further explored in Section~\ref{sec:parabolic} for the parabolic and Schr\"odinger equations.
	\end{remark}

	\subsection{Joint Lipschitz stability and uniqueness for \texorpdfstring{\(f\) and \(c\)}{f and c}}\label{sec:carleman}

	We prove Theorems~\ref{thm:fullpair} and~\ref{thm:fullpair-unique} in two steps.
	We first reduce joint recovery to estimating the difference in \(f/c^2\) on the set where the two speeds differ.
	Only in the second step do we use the product structure~\eqref{eq:qclass} to control this difference from two half-spaces where both speeds equal one.

	Throughout this subsection, let \((f_j,c_j)\), \(j=1,2\), satisfy the regularity bound~\eqref{eq:joint-regularity}.
	We assume the nondegeneracy condition~\eqref{eq:joint-nondegeneracy} and the geometric condition~\eqref{eq:joint-weight} for \(g=c_1^{-2}\,\mathrm{d}x^2\).

	\subsubsection{The difference field and its exterior estimate}

	Write
	\[
	q_j=f_j/c_j^2,\qquad D_q=q_1-q_2,\qquad D_f=f_1-f_2,\qquad D_c=c_1^2-c_2^2 .
	\]
	For any observation time \(S>0\), set
	\[
	X^2=\|D_f\|_{L^2(\Omega)}^2+\|D_c\|_{L^2(\Omega)}^2,\qquad
	\delta_S=\|\gamma u_1-\gamma u_2\|_{L^2(\Gamma\times(0,S))}.
	\]
	Throughout this subsection, constants may depend on \(n,\Omega,c_\pm,M_0,r_0,\lambda_0\) and, where indicated, on additional auxiliary parameters.

	Let \(w=u_1-u_2\) and \(V=z_1-z_2=\int_0^t w(s)\,\mathrm{d}s\).
	Subtracting the equations for the first time primitives gives
	\begin{equation}\label{eq:V}
		\begin{cases}
			V_{tt}-c_1^2\Delta V=D_c R,\qquad R=c_2^{-2}u_{2,t}
			&\text{in }\mathbb{R}^n\times(0,S),\\
			V(\cdot,0)=0,\qquad V_t(\cdot,0)=D_f &\text{in }\mathbb{R}^n .
		\end{cases}
	\end{equation}
	For each integer \(0\le\ell\le k+1\), we have \(D(A_{c_j}^{\ell/2})=H^\ell(\mathbb{R}^n)\) with uniformly equivalent graph and Sobolev norms.
	Indeed, the cases \(\ell=0,1\) follow from Section~\ref{sec:forward}, and the induction in steps of two follows from \(A_{c_j}v=-c_j^2\Delta v\) and boundedness of multiplication by \(c_j^{\pm2}\) on \(H^{\ell-2}\) for \(2\le\ell\le k+1\).
	We extend \(u_j\) evenly in time.
	The spectral representation then gives
	\[
	\sup_{t\in\mathbb{R}}\big(\|u_j(t)\|_{H^{k+1}(\mathbb{R}^n)}
	+\|u_{j,t}(t)\|_{H^k(\mathbb{R}^n)}\big)
	\le C\|f_j\|_{H^{k+1}(\mathbb{R}^n)} .
	\]
	In particular, \(V\in H^2(\mathbb{R}^n\times(0,S))\) and \(R\) is uniformly bounded since \(k>n/2\).
	The energy estimate for~\eqref{eq:V} on the whole space yields
	\begin{equation}\label{eq:joint-energy}
		\sup_{0\le t\le S}\big(\|V(t)\|_{H^1(\mathbb{R}^n)}+\|V_t(t)\|_{L^2(\mathbb{R}^n)}\big)
		\le C_S X .
	\end{equation}

	Estimating \(D_f=V_t(0)\) by a Carleman argument directly on \(\Omega\) would introduce boundary terms involving spatial derivatives of \(V\).
	The data control \(\gamma V_t=\gamma w\) and, by time integration, \(\gamma V\) in \(L^2\), but give no direct bound for \(\partial_\nu V\).
	We therefore work on a larger domain \(D\) with \(\Omega\Subset D\) and apply the estimate to \(\psi V\), where \(\psi\in C_c^\infty(D)\) equals one near \(\overline\Omega\).
	The surface \(\Gamma\) is now interior to \(D\), and \(\psi V\) vanishes near \(\partial D\).
	The cutoff introduces terms involving \(V\) and \(\nabla V\) only on \(\operatorname{supp}\nabla\psi\Subset\Omega_{\mathrm{e}}\).
	The following local estimate suffices to control these terms by \(\delta_S\).

	\begin{lemma}\label{lem:joint-exterior}
		For every bounded open set \(U\Subset\Omega_{\mathrm{e}}\),
		\begin{equation}\label{eq:joint-exterior}
			\sup_{0\le t\le S}\|w(t)\|_{L^2(\Omega_{\mathrm{e}})}
			+\|V\|_{L^2(0,S;H^1(U))}\le C_{S,U}\delta_S .
		\end{equation}
	\end{lemma}

	\begin{proof}
		In \(\Omega_{\mathrm{e}}\), \(w\) solves the free wave equation with zero initial data.
		By finite propagation we can choose a ball \(B\) containing \(\overline\Omega\cup\overline U\) such that \(w\) vanishes near and outside \(\partial B\) for \(0\le t\le S\).
		Set \(A=B\setminus\overline\Omega\) and let \(\nu_A\) be its outer unit normal.

		We estimate \(w(t)\) by duality.
		Fix \(0<t\le S\) and a real-valued \(g_0\in C_c^\infty(A)\).
		Let \(p(x,s)\) solve \(p_{ss}-\Delta p=0\) in \(A\times(0,t)\) with zero Dirichlet data and \((p,p_s)|_{s=t}=(0,g_0)\).
		Since \(g_0\in H_0^1(A)\), the spectral representation for the Dirichlet Laplacian gives
		\[
		p\in C^1([0,t];H_0^1(A))\cap C^2([0,t];L^2(A)).
		\]
		Since \(w=0\) on \(\partial B\), only the normal derivative of \(p\) on \(\Gamma\) enters Green's formula.
		In each Lipschitz graph chart on \(\Gamma\), the outward vertical unit vector has a uniformly positive normal component.
		A finite partition of unity gives \(H\in C_c^\infty(B;\mathbb{R}^n)\) with \(H\cdot\nu_A\ge b>0\) almost everywhere on \(\Gamma\).
		Applying the Rellich formula~\cite[Corollary~2] {ancona1998rellich} to \(p(s)\in H_0^1(A)\) with \(\Delta p(s)=p_{ss}(s)\in L^2(A)\) gives
		\[
		\frac12\int_{\partial A}(H\cdot\nu_A)|\partial_{\nu_A}p|^2\,\mathrm{d}S
		=\int_A \biggl(p_{ss}H\cdot\nabla p
		+\sum_{i,j=1}^n\partial_i H_j\,\partial_i p\,\partial_j p
		-\frac12(\nabla\cdot H)|\nabla p|^2\biggr)\,\mathrm{d}x.
		\]
		Since \(H=0\) on \(\partial B\), only \(\Gamma\) contributes to the boundary integral.
		Using \(H\cdot\nu_A\ge b\) on \(\Gamma\), we obtain
		\[
		\frac b2\|\partial_{\nu_A}p(s)\|_{L^2(\Gamma)}^2
		\le \int_A p_{ss}H\cdot\nabla p\,\mathrm{d}x
		+C\|H\|_{W^{1,\infty}(A)}\|\nabla p(s)\|_{L^2(A)}^2.
		\]
		Using \(p_s(s)\in H_0^1(A)\), we write
		\[
		\int_A p_{ss}\,H\cdot\nabla p\,\mathrm{d}x
		=\frac{\mathrm{d}}{\mathrm{d}s}\int_A p_sH\cdot\nabla p\,\mathrm{d}x
		+\frac12\int_A(\nabla\cdot H)|p_s|^2\,\mathrm{d}x.
		\]
		Integrating in \(s\) and using conservation of energy, we obtain
		\[
		\|\partial_{\nu_A}p\|_{L^2(\Gamma\times(0,t))}\le C_S\|g_0\|_{L^2(A)}.
		\]
		Green's formula for \(w\) and \(p\) now yields
		\[
		\left|\int_A w(t)g_0\,\mathrm{d}x\right|
		=\left|\int_0^t\int_\Gamma w\,\partial_{\nu_A}p\,\mathrm{d}S\,\mathrm{d}s\right|
		\le C_S\delta_S\|g_0\|_{L^2(A)}.
		\]
		By duality and the choice of \(B\),
		\[
		\|w(t)\|_{L^2(\Omega_{\mathrm{e}})}\le C_S\delta_S,\qquad 0\le t\le S.
		\]

		Since \(V_t=w\) and \(V(0)=0\), we also have \(\sup_{0\le t\le S}\|V(t)\|_{L^2(A)}\le C_S\delta_S\).
		Choose \(\eta\in C_c^\infty(A)\) equal to one on \(U\).
		Testing \(V_{tt}-\Delta V=0\) in \(A\) against \(\eta^2 V\) and integrating by parts in time and space give
		\[
		\begin{aligned}
			\int_0^S\int_A\eta^2|\nabla V|^2\,\mathrm{d}x\,\mathrm{d}t
			&\le C_\eta\int_0^S\int_A(|w|^2+|V|^2)\,\mathrm{d}x\,\mathrm{d}t\\
			&\quad+C_\eta\|w(S)\|_{L^2(A)}\|V(S)\|_{L^2(A)}
			\le C_{S,U}\delta_S^2.
		\end{aligned}
		\]
		The proof is complete.
	\end{proof}

	\subsubsection{Reduction of joint recovery to the quotient}

	We first record a weighted estimate for the initial velocity given in Lemma~\ref{lem:identity-initial}, choosing the time interval such that the exponential weight in the remainder is strictly smaller than the initial weight.
	Let \(D\) be a bounded Lipschitz domain and suppose that \(c,d\) satisfy~\eqref{eq:fc-operators}--\eqref{eq:fc-geometry} on \(\overline D\) with \(\sigma=1\).
	Choose \(S>0\) and \(a\in(0,1)\) such that \(aS^2>d_+-d_-\), and set \(\Phi=d-at^2\). 
	Let \(Y\in H^2(D\times(0,S))\) satisfy \(Y(0)=0\), with zero lateral traces of \(Y,Y_t,\nabla Y\).
	Write \(E_Y\) for the energy~\eqref{eq:fc-energy} on \(D\).
	In~\eqref{eq:fc-initial-velocity}, take \(t_+=S\) and \(M=d_+\). Then
	\[
	\max\{0,d_+-aS^2\}=d_--\zeta<d_-
	\]
	with \(\zeta=\min\{d_-,aS^2-(d_+-d_-)\}>0\).
	Thus, for all sufficiently large \(\tau\),
	\begin{equation}\label{eq:estimate_initial2}
		\int_D\mathrm{e}^{2\tau d}|Y_t(0)|^2\,\mathrm{d}x
		\le C\int_0^S\int_D\mathrm{e}^{2\tau\Phi}|Y_{tt}-c^2\Delta Y|^2\,\mathrm{d}x\,\mathrm{d}t
		+C\tau^3\mathrm{e}^{2\tau(d_--\zeta)}
		\sup_{0\le t\le S}E_Y(t).
	\end{equation}

	The source in~\eqref{eq:V} still involves \(D_c\).
	The nondegeneracy condition~\eqref{eq:joint-nondegeneracy} allows us to bound \(D_c\) in terms of \(D_f\) and \(D_q\).
	The following reduction does not require the product structure~\eqref{eq:qclass}.

	\begin{theorem}\label{thm:recover_c}
		Let \((f_j,c_j)\), \(j=1,2\), satisfy the regularity bound~\eqref{eq:joint-regularity}.
		Assume the nondegeneracy condition~\eqref{eq:joint-nondegeneracy} and the geometric condition~\eqref{eq:joint-weight} for \(c_1\).
		Set \(D_{12}=\{x\in\Omega:c_1(x)\ne c_2(x)\}\).
		There exist \(S_0,C>0\), depending only on \(n,\Omega,c_\pm,M_0,r_0,\lambda_0\), such that
		\begin{equation}\label{eq:recover_c}
			X\le C\bigl(\|D_q\|_{L^2(D_{12})}+\delta_S\bigr),\qquad S\ge S_0.
		\end{equation}
		If \(D_q=0\) almost everywhere in \(D_{12}\) and \(\delta_T=0\) with \(T\) satisfying~\eqref{eq:joint-unique-time}, then \(X=0\).
	\end{theorem}

	\begin{proof}
		\textbf{Step 1. The exterior cutoff.}
		We first show that the region where either speed differs from one stays a fixed distance from \(\Gamma\).
		By Sobolev embedding, the initial pressures have a common Lipschitz bound \(L\ge1\) depending only on \(n,M_0\).
		They vanish on \(\Gamma\) by continuity and the support assumption.
		Set
		\begin{equation}\label{eq:E}
			E=\{x:\max(|f_1(x)|,|f_2(x)|)\ge r_0\}.
		\end{equation}
		By~\eqref{eq:joint-nondegeneracy}, \(c_1=c_2=1\) almost everywhere outside \(E\).
		Thus
		\begin{equation}\label{eq:joint-support}
			\operatorname{supp}(c_1-1)\cup\operatorname{supp}(c_2-1)\subseteq E
			\subseteq\{x\in\Omega:\operatorname{dist}(x,\Gamma)\ge r_0/L\}.
		\end{equation}
		In particular \(c_1\) is \(C^2\) across \(\Gamma\) with a uniform bound.

		To apply~\eqref{eq:estimate_initial2} with unequal boundary measurements, we work on a fixed domain \(D\) slightly larger than \(\Omega\) and apply a cutoff.
		Extend \(d_0\) to \(\mathbb{R}^n\) with a uniform \(W^{3,\infty}\) bound by the extension theorem for Lipschitz domains~\cite[Chapter VI, Theorem~5]{stein1970singular}.
		The extension has uniformly Lipschitz second derivatives.
		Thus the Hessian and gradient inequalities in \eqref{eq:joint-weight} hold with \(\lambda_0/2\) on a fixed neighborhood of \(\overline\Omega\).
		Mollification at a sufficiently small fixed scale preserves these inequalities with \(\lambda_0/4\) and gives a uniform \(C^3\) bound.
		Choose a smooth bounded domain \(D\) containing \(\overline\Omega\) with closure in this neighborhood.
		Apply Remark~\ref{rem:weight-normalization} with the resulting \(C^3\) bound and \(\lambda_0/4\) to obtain \(d\) satisfying~\eqref{eq:fc-geometry} on \(\overline D\) with uniform \(d_\pm\).
		Take \(a=1/2\) and fix \(S_0\) with \(S_0^2/2>d_+-d_-\).

		Choose \(\psi\in C_c^\infty(D)\) equal to one near \(\overline\Omega\) and put \(Y=\psi V\).
		Since \(c_1=1\) on \(\operatorname{supp}\nabla\psi\Subset\Omega_{\mathrm{e}}\),~\eqref{eq:V} gives
		\begin{equation}\label{eq:joint-cutoff}
			Y_{tt}-c_1^2\Delta Y=D_c R+F,\qquad
			F=-2\nabla\psi\cdot\nabla V-(\Delta\psi)V .
		\end{equation}
		The cutoff preserves the initial data \(Y(0)=0\), \(Y_t(0)=D_f\) and makes all lateral traces on \(\partial D\) vanish.
		Choose \(U\) with \(\operatorname{supp}\nabla\psi\subset U\Subset D\setminus\overline\Omega\).
		Since \(F\) is supported in \(U\) at each time, we can apply~\eqref{eq:joint-exterior} to estimate \(F\).
		Together with~\eqref{eq:joint-energy}, this gives for each fixed \(S\ge S_0\)
		\begin{equation}\label{eq:joint-cutoff-bounds}
			\|F\|_{L^2(D\times(0,S))}\le C_S\delta_S,\qquad
			\sup_{0\le t\le S}E_Y(t)\le C_S X^2 .
		\end{equation}

		\smallskip
		\noindent\textbf{Step 2. Stability.}
		Apply~\eqref{eq:estimate_initial2} at \(S=S_0\).
		The small factor needed to absorb the contribution of \(D_c\) comes from the time integral \(\int_0^{S_0}\mathrm{e}^{-2\tau at^2}\,\mathrm{d}t\le C\tau^{-1/2}\). Together with the uniform bound on \(R\) and~\eqref{eq:joint-cutoff-bounds}, it gives
		\begin{equation}\label{eq:estimate_c}
			\int_\Omega\mathrm{e}^{2\tau d}|D_f|^2\,\mathrm{d}x
			\le C\tau^{-1/2}\int_\Omega\mathrm{e}^{2\tau d}|D_c|^2\,\mathrm{d}x
			+ C\tau^3\mathrm{e}^{2\tau(d_--\zeta)}X^2
			+C\mathrm{e}^{2\tau d_+}\delta_{S_0}^2.
		\end{equation}
		Since \(D_{12}\subseteq\{c_1\ne1\}\cup\{c_2\ne1\}\),~\eqref{eq:joint-nondegeneracy} gives \(\max(|f_1|,|f_2|)\ge r_0\) almost everywhere on \(D_{12}\).
		The identities \(D_f=c_1^2 D_q+D_c q_2=c_2^2 D_q+D_c q_1\) and \(D_c=0\) off \(D_{12}\) give
		\begin{equation}\label{eq:pointwise-Dc}
			|D_c|\le (c_+^2/r_0)\chi_{D_{12}}\bigl(|D_f|+c_+^2|D_q|\bigr)
			\qquad\text{a.e.\ in }\Omega.
		\end{equation}
		Thus, with \(A_\tau=\int_\Omega\mathrm{e}^{2\tau d}(|D_f|^2+|D_c|^2)\,\mathrm{d}x\ge\mathrm{e}^{2\tau d_-}X^2\), \eqref{eq:estimate_c} and \eqref{eq:pointwise-Dc} yield
		\[
		\begin{aligned}
			A_\tau &\le C\int_\Omega\mathrm{e}^{2\tau d}|D_f|^2\,\mathrm{d}x
			+C\mathrm{e}^{2\tau d_+}\|D_q\|_{L^2(D_{12})}^2 \\
			&\le C\big(\tau^{-1/2}+\tau^3\mathrm{e}^{-2\tau\zeta}\big)A_\tau
			+C\mathrm{e}^{2\tau d_+}\bigl(\|D_q\|_{L^2(D_{12})}^2+\delta_{S_0}^2\bigr).
		\end{aligned}
		\]
		Choose and fix \(\tau\) so that the coefficient of \(A_\tau\) on the right is at most \(1/2\).
		This proves~\eqref{eq:recover_c} because \(\delta_{S_0}\le\delta_S\) for \(S\ge S_0\).

		\smallskip
		\noindent\textbf{Step 3. Equal measurements.}
		Suppose \(D_q=0\) almost everywhere on \(D_{12}\) and \(\delta_T=0\).
		In this case we can dispense with the cutoff and use the original geometric bounds on \(\overline\Omega\).
		Assume that \(T\) satisfies~\eqref{eq:joint-unique-time}.
		By Remark~\ref{rem:weight-normalization}, \(d=\kappa(d_0+M_0+1)\) satisfies~\eqref{eq:fc-geometry} on \(\overline\Omega\) with \(d_-=\min_{\overline{\Omega}}d\), \(d_+=\max_{\overline{\Omega}}d\) and \(d_+-d_-<T^2\).
		By Lemma~\ref{lem:exterior-vanishing}, \(V=0\) in the exterior, so the whole-space regularity of \(V\) gives zero lateral traces of \(V,V_t,\nabla V\) on \(\Gamma\).
		Apply~\eqref{eq:estimate_initial2} directly on \(D=\Omega\) to \(Y=V\), with \(S=T\) and \(a\in((d_+-d_-)/T^2,1)\).
		The same argument with \(F=0\) gives \(A_\tau=0\), and hence \(X=0\).
	\end{proof}

	\subsubsection{Recovery of the quotient from two half-spaces}

	We now impose the product condition~\eqref{eq:qclass} on each configuration and write \(q_j(x',x_n)=G_j(x')\varphi_j(x_n)\), \(j=1,2\).
	To control \(D_q\) on \(D_{12}\), we estimate it in two half-spaces where \(D_q=D_f\).
	We restrict \(x_1\) in one half-space and \(x_n\) in the other so that the restrictions act on different factors, \(G_j\) and \(\varphi_j\), respectively.
	Recall the set \(E\) in~\eqref{eq:E} and the Lipschitz bound \(L\) used in~\eqref{eq:joint-support} and set
	\(r_*=r_0/(8L)\).

	If \(E=\varnothing\), then \(c_1=c_2=1\) and hence \(D_{12}=\varnothing\).
	In this case, both Theorems~\ref{thm:fullpair} and~\ref{thm:fullpair-unique} follow directly from Theorem~\ref{thm:recover_c}.
	In the remainder of this subsubsection, we assume that \(E\) is a nonempty compact subset of \(\Omega\).
	For \(i=1,n\), set
	\begin{equation}\label{eq:joint-halves}
		b_i=\max_{x\in E}x_i,\qquad U_i=\{x\in\mathbb{R}^n:x_i>b_i+2r_*\}.
	\end{equation}
	By~\eqref{eq:joint-support}, \(c_1=c_2=1\) throughout \(\{x_i>b_i\}\).
	The gap of width \(2r_*\) leaves room for a cutoff, while keeping one of the \(f_j\) nonzero.
	The half-spaces are used only in the proof and need not be known from the measurements.

	\begin{lemma}\label{lem:joint-product}
		There is a constant \(C\) depending only on \(n,c_\pm,M_0,r_0\) such that
		\begin{equation}\label{eq:joint-local-global}
			\|D_q\|_{L^2(\Omega)}
			\le C\big(\|D_q\|_{L^2(U_1)}+\|D_q\|_{L^2(U_n)}\big).
		\end{equation}
	\end{lemma}

	\begin{proof}
		Choose \(x^{(i)}\in E\) attaining \(b_i\).
		For at least one \(j\) we have \(|f_j(x^{(i)})|\ge r_0\), so \(|f_j|\ge r_0/2\) in \(B(x^{(i)},4r_*)\).
		This ball lies in \(\Omega\), and its intersection with \(U_i\) contains \(B(x^{(i)}+3r_* e_i,r_*/2)\), where \(e_i\) is the \(i\)-th coordinate vector.
		Since \(q_j=f_j\) in \(U_i\), there are uniform \(m,M>0\) such that
		\[
		\max_{j=1,2}\|q_j\|_{L^2(U_i)}\ge m,\quad i=1,n,\qquad
		\max_{j=1,2}\|q_j\|_{L^2(\mathbb{R}^n)}\le M.
		\]
		The index attaining the maximum may depend on \(i\).

		Write \(\varepsilon_i=\|D_q\|_{L^2(U_i)}\).
		If \(\varepsilon_i\ge m/2\) for some \(i\), then~\eqref{eq:joint-local-global} follows from \(\|D_q\|_{L^2(\Omega)}\le2M\).
		Otherwise the triangle inequality gives \(\|q_1\|_{L^2(U_i)}\ge m/2\) for \(i=1,n\).
		By the product structure, we have
		\[
		q_j(x',s)q_j(y',t)=q_j(x',t)q_j(y',s),\qquad j=1,2
		\]
		for a.e. \((x',s)\in\mathbb{R}^n\) and \((y',t)\in U_1\cap U_n\).
		Taking the \(L^2\) norm of the identity for \(j=1\) and applying Fubini's theorem give
		\[
		\|q_1\|_{L^2(U_1\cap U_n)}
		=\frac{\|q_1\|_{L^2(U_1)}\|q_1\|_{L^2(U_n)}}{\|q_1\|_{L^2(\mathbb{R}^n)}}\ge \frac{m^2}{4M}.
		\]
		Subtracting the two identities gives
		\[
		D_q(x',s)q_1(y',t)
		=D_q(x',t)q_1(y',s)+q_2(x',t)D_q(y',s)-q_2(x',s)D_q(y',t).
		\]
		Taking the \(L^2\) norm and applying Fubini's theorem again yield
		\[
		\frac{m^2}{4M}\|D_q\|_{L^2(\Omega)}
		\le M\big(\varepsilon_1+\varepsilon_n+\|D_q\|_{L^2(U_1\cap U_n)}\big)
		\le 2M(\varepsilon_1+\varepsilon_n),
		\]
		which proves~\eqref{eq:joint-local-global}.
	\end{proof}

	\begin{proof}[Proof of Theorem~\ref{thm:fullpair}]
		Since \(\|D_q\|_{L^2(D_{12})}\le\|D_q\|_{L^2(\Omega)}\), Theorem~\ref{thm:recover_c} and Lemma~\ref{lem:joint-product} give a fixed \(C_0\) such that
		\begin{equation}\label{eq:joint-reduction}
			X^2\le C_0\big(\|D_q\|_{L^2(U_1)}^2+\|D_q\|_{L^2(U_n)}^2+\delta_S^2\big),
			\qquad S\ge S_0 .
		\end{equation}
		We estimate the two local terms by applying~\eqref{eq:estimate_initial2} to the free wave equation.

		Use the domain \(D\), the cutoff \(\psi\), and the field \(Y=\psi V\) from~\eqref{eq:joint-cutoff}.
		For \(i=1,n\), choose a smooth cutoff \(\chi_i(x_i)\) that vanishes for \(x_i\le b_i+r_*/2\) and equals one for \(x_i\ge b_i+r_*\), with its first two derivatives bounded in terms of \(r_*\).
		Since both sound speeds equal one on the support of \(\chi_i\), the function \(Y_i=\chi_i Y\) satisfies
		\[
		(\partial_t^2-\Delta)Y_i=\chi_i F-2\chi_i'\partial_i Y-\chi_i'' Y,\qquad
		Y_i(0)=0,\qquad Y_{i,t}(0)=\chi_i D_f.
		\]
		In particular, \(Y_{i,t}(0)=D_q\) on \(D\cap U_i\).
		The terms involving derivatives of \(\chi_i\) are supported in \(\{x_i\le b_i+r_*\}\).
		By~\eqref{eq:joint-cutoff-bounds}, their \(L^2(D\times(0,S))\) norms are bounded by \(C_S X\).

		Choose \(L_D>0\) with \(D\subset B(0,L_D)\) and fix \(R_*>L_D\) so large that \(2R_*r_*-L_D^2>1\).
		The Euclidean weights \(d_i(x)=|x+R_*e_i|^2\) satisfy~\eqref{eq:fc-geometry} with \(d_\pm={(R_*\pm L_D)}^2\).
		Expanding the square gives
		\begin{equation}\label{eq:joint-weight-gap}
			\inf_{D\cap U_i}d_i-\sup_{D\cap\{x_i\le b_i+r_*\}}d_i
			\ge 2R_*r_*-L_D^2>1 .
		\end{equation}
		Fix \(T_0\ge S_0\) with \(T_0^2/2>d_+-d_-+1\) for these weights.
		Apply~\eqref{eq:estimate_initial2} to \(Y_i\) with \(c=1\), \(d=d_i\), \(a=1/2\), and \(S=T_0\).
		By~\eqref{eq:joint-cutoff-bounds}, 
		\[
		\|\chi_i F\|_{L^2(D\times(0,T_0))}\le C\delta_{T_0},
		\qquad \sup_{0\le t\le T_0} E_{Y_i}(t)\le C X^2.
		\]
		By~\eqref{eq:joint-weight-gap}, on the supports of \(\chi_i'\) and \(\chi_i''\) we have \(d_i(x)-at^2\le\inf_{D\cap U_i}d_i-1\) for \(x\in D\).
		Since \(D_q\) vanishes outside \(\overline\Omega\), restricting the initial integral to \(D\cap U_i\) and dividing by \(\exp(2\tau\inf_{D\cap U_i}d_i)\) gives
		\begin{equation}\label{eq:joint-local}
			\|D_q\|_{L^2(U_i)}^2
			\le C(1+\tau^3)\mathrm{e}^{-2\tau\zeta_1}X^2
			+C\mathrm{e}^{2\tau(d_+-d_-)}\delta_{T_0}^2 ,
		\end{equation}
		where \(\zeta_1=\min\{1,d_-\}>0\) and \(C\) is independent of \(\tau\) and the pair.

		The constant \(C_0\) in~\eqref{eq:joint-reduction} was fixed before choosing the Carleman parameter in~\eqref{eq:joint-local}.
		We can therefore fix \(\tau\) large enough that \(2C_0C(1+\tau^3)\mathrm{e}^{-2\tau\zeta_1}\le1/2\).
		Substitution into~\eqref{eq:joint-reduction} and absorption give \(X\le C\delta_{T_0}\).
		Using \(c_1+c_2\ge2c_-\) and \(\delta_{T_0}\le\delta_T\) for \(T\ge T_0\) proves~\eqref{eq:fullouter}.
	\end{proof}

	For uniqueness, we use unique continuation to prove that \(D_q\) vanishes on the two half-spaces.
	We will use~\eqref{eq:joint-unique-time} to join each point there to the exterior by a path of length less than \(T\) along which both speeds equal one.

	\begin{proof}[Proof of Theorem~\ref{thm:fullpair-unique}]
		By Remark~\ref{rem:weight-normalization}, the function \(d=\kappa(d_0+M_0+1)\) satisfies~\eqref{eq:fc-geometry} on \(\overline\Omega\) for \(g=c_1^{-2}\,\mathrm{d}x^2\).
		By Lemma~\ref{lem:exterior-vanishing} and even extension in time, \(w=0\) in \(\Omega_{\mathrm{e}}\times(-T,T)\).
		For \(i=1,n\), \(w\) solves the free wave equation throughout \(\{x_i>b_i\}\times(-T,T)\).

		Fix \(x\in\Omega\) with \(x_i>b_i\).
		Choose a unit vector \(v\) perpendicular to \(e_i\) with \(\nabla d(x)\cdot v\ge0\).
		The ray \(x+sv\) stays in the same half-space since \(x_i\) is constant along it.
		Let \(\ell\) be the distance to its first intersection with \(\Gamma\).
		The metric is Euclidean along this segment.
		Thus \(\frac{\mathrm{d}^2}{\mathrm{d}s^2}d(x+sv)\ge2\) for \(0<s<\ell\), and
		\[
		\ell^2\le d(x+\ell v)-d(x)\le\max_{\overline\Omega}d-\min_{\overline\Omega}d<T^2 .
		\]
		Since \(\Omega\) is Lipschitz, the boundary point \(x+\ell v\) is approached by exterior points in the same open half-space.
		Choose one at distance less than \(T\) from \(x\).
		The segment joining it to \(x\) lies entirely in the half-space, so applying Lemma~\ref{lem:path-uc} with constant coefficients and zero center time gives \(w(x,0)=0\).
		It follows that \(D_q=D_f=0\) on both \(U_1\) and \(U_n\).
		Lemma~\ref{lem:joint-product} gives \(D_q=0\) in \(\Omega\), and the last assertion of Theorem~\ref{thm:recover_c} gives \(X=0\).
	\end{proof}
	
	\section{Joint recovery for the general hyperbolic equation}
	\label{sec:general-hyperbolic}
	
	We first recover \(\sigma,f,h\) from an arbitrarily short observation on the portions of two faces specified in Theorem~\ref{thm:general-hyperbolic-faces}.
	The first two terms of the Laplace transform on the top face determine the profiles up to a constant factor, which the adjacent face fixes.
	We then recover \(c\) from measurements on the entire boundary by unique continuation and a Carleman estimate.
	
	\subsection{Setup and time primitives}
	\label{subsec:general-primitive}
	
	We work in the product geometry of Subsubsection~\ref{subsec:general-hyperbolic-results} under Admissibility condition~\ref{ass:general-structure} (and Admissibility condition~\ref{ass:general-c} in Subsection~\ref{subsec:general-exact-c}).
	We write \(f_j(x'',x_{n-1})\), \(h_j(x',x'')\), and \(\sigma_j(x')\) for the profiles of the \(j\)-th configuration.
	
	By Section~\ref{sec:forward} with \(\rho=c^{-2}\), the mild solution \(u\in C([0,T];L^2(\mathbb{R}^n))\) of~\eqref{eq:intro-general-wave} has time primitive \(z(t)=\int_0^t u(s)\,\mathrm{d}s\in C([0,T];H^1(\mathbb{R}^n))\cap C^1([0,T];L^2(\mathbb{R}^n))\) solving
	\[
	\partial_t(\rho z_t)-\nabla\cdot(\sigma\nabla z)=\rho h,
	\qquad z(0)=0,\quad z_t(0)=f,
	\]
	in the weak energy sense (even when \(f,h,\sigma\) jump across \(\Gamma\)), and the weak Dirichlet trace~\eqref{eq:weak-observation} satisfies \(\gamma u=\partial_t(\gamma z)\) in \(\mathcal{D}'((0,T);H^{1/2}(\Gamma))\).
	
	\subsection{Recovery of \texorpdfstring{\(\sigma,f,h\)}{sigma, f, h} from portions of two faces}
	
	For the faces \(S_{n-1}, S_n\), \(\partial_\nu\) denotes the outward normal derivative and boundary values of \(f,h\) and their derivatives are taken from inside \(\Omega\).
	
	\begin{lemma}\label{lem:face-laplace}
		Let \(u\) solve~\eqref{eq:intro-general-wave} under Admissibility condition~\ref{ass:general-structure}, and set \(U_p=\int_0^\infty \mathrm{e}^{-pt}u(t)\,\mathrm{d}t\) for \(p\ge 1\).
		Let \(S\in\{S_{n-1},S_n\}\), let \(F\Subset S\) be a compact patch, and set \(a(x')=\sqrt{\sigma_0(x')}\) and \(A(x')=a(x')/(a(x')+1)\).
		Then
		\begin{equation}\label{eq:face-laplace-expansion}
			\gamma U_p
			=\frac{A f|_S}{p}
			+\frac{A(h|_S-a\partial_\nu f|_S)}{p^2}
			+O_{L^2(F)}(p^{-5/2}),
			\qquad p\to\infty.
		\end{equation}
	\end{lemma}
	
	\begin{proof}
		We divide the proof into three steps.
		
		\smallskip
		\noindent\textbf{Step 1. Localization to a half-space model.}
		Introduce local coordinates \((\theta,s)\in\mathbb{R}^{n-1}\times\mathbb{R}\) with \(s<0\) inside \(\Omega\) and \(\partial_\nu=\partial_s\).
		Near \(F\), we have \(c=1\) (since \(\operatorname{supp}(c-1)\subset K\Subset\Omega\)) and \(\sigma=\sigma_0(x')\) independent of \(s\).
		Using a smooth tangential cutoff, extend \(a=\sqrt{\sigma_0}\in W^{2,\infty}(Q')\) to a uniformly positive \(W^{2,\infty}(\mathbb{R}^{n-1})\) function equal to \(1\) away from \(F\) and bounded above by \(a_+=\max\{1,\sqrt{\sigma_+}\}\), and define \(\widetilde{\sigma}(\theta,s)=a(\theta)^2\) for \(s<0\) and \(\widetilde{\sigma}(\theta,s)=1\) for \(s>0\).
		Multiplying \(f|_\Omega\) and \(h|_\Omega\) by a smooth cutoff equal to \(1\) near \(F\) and supported in their \(C^3\) neighborhood yields compactly supported \(C^3\) functions \(\phi,\psi\) on \(\{s\le 0\}\), extended by zero to \(s>0\), with one-sided traces \(\phi_0,\psi_0\) and normal derivatives \(\phi_{s,0},\psi_{s,0}\).
		
		Let \(\widetilde{u}\) be the mild solution for \((c=1,\widetilde{\sigma},\phi,\psi)\), with time primitive \(\widetilde{z}\).
		Since the coefficients, forcing, and initial data for \(z\) and \(\widetilde{z}\) coincide near \(F\) (including across \(s=0\)), the standard finite-propagation energy argument on a shrinking cone yields a neighborhood \(N\) of \(F\) and \(\tau>0\) such that \(z=\widetilde{z}\) in \(N\times[0,\tau]\).
		
		\smallskip
		\noindent\textbf{Step 2. Boundary-layer expansion in the half-space.}
		The Laplace transform \(\widetilde{U}_p\) of \(\widetilde{u}\) satisfies \((p^2-\nabla\cdot\widetilde{\sigma}\nabla)\widetilde{U}_p=(p\phi+\psi)\mathbf{1}_{\{s<0\}}\).
		Define
		\[
		\begin{split}
			B_p&=\frac{\phi}{p}+\frac{\psi}{p^2},
			\qquad
			C_p=\frac{A\phi_0}{p}+\frac{A(\psi_0-a\phi_{s,0})}{p^2}-\frac{a^2\psi_{s,0}}{(a+1)p^3},
			\qquad
			D_p=C_p-\frac{\phi_0}{p}-\frac{\psi_0}{p^2},\\
			V_p(\theta,s)&=
			\begin{cases}
				B_p(\theta,s)+D_p(\theta)\mathrm{e}^{ps/a(\theta)}, & s<0,\\
				C_p(\theta)\mathrm{e}^{-ps}, & s>0.
			\end{cases}
		\end{split}
		\]
		Then \(V_p\) is continuous at \(s=0\), and
		\begin{equation}\label{eq:face-layer-flux}
			\partial_s V_p(0+)=-pC_p=\frac{a^2\phi_{s,0}}{p}+\frac{a^2\psi_{s,0}}{p^2}+paD_p=a^2\partial_s V_p(0-).
		\end{equation}
		Thus \(V_p\in H^1(\mathbb{R}^n)\) has continuous conormal flux, so the residual \(R_p=(p^2-\nabla\cdot\widetilde{\sigma}\nabla)V_p-(p\phi+\psi)\mathbf{1}_{\{s<0\}}\) has no interface term.
		In each half-space, the normal second derivative of the exponential cancels its \(p^2\) term, leaving the bulk term \(-\nabla\cdot(a^2\nabla B_p)\) in \(s<0\) of \(L^2\) norm \(O(p^{-1})\), plus tangential derivatives of the layer terms.
		Since \(a\in W^{2,\infty}\) and \(\phi,\psi\) are \(C^3\) up to \(s=0\), the amplitudes \(C_p,D_p\) and their first two tangential derivatives are \(O(p^{-1})\) with fixed compact support.
		Integrating \((1+|ps|^4)\mathrm{e}^{2ps/a_+}\) over \(s<0\) gives
		\[
		\|\nabla_\theta\cdot(a^2\nabla_\theta(D_p\mathrm{e}^{ps/a}))\|_{L^2(s<0)}
		+\|\Delta_\theta(C_p\mathrm{e}^{-ps})\|_{L^2(s>0)}
		\le Cp^{-3/2},
		\qquad \|R_p\|_{L^2(\mathbb{R}^n)}\le Cp^{-1}.
		\]
		Testing the equation for \(E_p=\widetilde{U}_p-V_p\) against \(\overline{E_p}\) yields \(\|E_p\|_{L^2(\mathbb{R}^n)}\le p^{-2}\|R_p\|_{L^2(\mathbb{R}^n)}\) and \(\|\nabla E_p\|_{L^2(\mathbb{R}^n)}\le Cp^{-1}\|R_p\|_{L^2(\mathbb{R}^n)}\).
		By the upper half-space trace inequality,
		\[
		\|E_p(\cdot,0)\|_{L^2(\mathbb{R}^{n-1})}^2
		\le 2\|E_p\|_{L^2(s>0)}\|\partial_s E_p\|_{L^2(s>0)}
		\le Cp^{-3}\|R_p\|_{L^2(\mathbb{R}^n)}^2
		\le Cp^{-5}.
		\]
		Since \(\gamma V_p=C_p\), we obtain
		\begin{equation}\label{eq:halfspace-laplace-expansion}
			\gamma\widetilde{U}_p
			=\frac{A\phi_0}{p}+\frac{A(\psi_0-a\phi_{s,0})}{p^2}+O_{L^2(\mathbb{R}^{n-1})}(p^{-5/2}).
		\end{equation}
		
		\smallskip
		\noindent\textbf{Step 3. Transfer to the original trace.}
		From the spectral representations, \(\|z(t)\|_{H^1(\mathbb{R}^n)}+\|\widetilde{z}(t)\|_{H^1(\mathbb{R}^n)}\le C(1+t^2)\) for \(t\ge 0\), and integration by parts gives \(U_p=p\int_0^\infty \mathrm{e}^{-pt}z(t)\,\mathrm{d}t\) (and similarly for \(\widetilde{U}_p\)) in \(H^1(\mathbb{R}^n)\).
		Since \(z=\widetilde{z}\) near \(F\) for \(0\le t\le\tau\), the trace theorem gives
		\[
		\|\gamma(U_p-\widetilde{U}_p)\|_{L^2(F)}
		\le Cp\int_\tau^\infty \mathrm{e}^{-pt}(1+t^2)\,\mathrm{d}t
		\le C\mathrm{e}^{-p\tau},
		\qquad p\ge 1.
		\]
		Combining this with~\eqref{eq:halfspace-laplace-expansion} proves~\eqref{eq:face-laplace-expansion}.
	\end{proof}
	
	\begin{proof}[Proof of Theorem~\ref{thm:general-hyperbolic-faces}]
		Let \(z_j(t)=\int_0^t u_j(s)\,\mathrm{d}s\) and \(U_{j,p}=\int_0^\infty \mathrm{e}^{-pt}u_j(t)\,\mathrm{d}t\) (\(j=1,2\)).
		By Lemma~\ref{lem:exterior-vanishing}, \(\gamma(z_1-z_2)=0\) in \(L^2(\Sigma)\) for \(0\le t\le T\).
		Integrating by parts as in Step~3 of Lemma~\ref{lem:face-laplace} yields
		\begin{equation}\label{eq:equal-data-laplace-tail}
			\|\gamma(U_{1,p}-U_{2,p})\|_{L^2(\Sigma)}
			\le Cp\int_T^\infty \mathrm{e}^{-pt}(1+t^2)\,\mathrm{d}t
			\le C\mathrm{e}^{-pT}.
		\end{equation}
		On each compact patch \(F\) of either open face, restrict~\eqref{eq:face-laplace-expansion} to \(F\cap\Sigma\).
		Multiplying the difference first by \(p\) and then, after cancellation of the leading term, by \(p^2\), we obtain equality of both coefficients in \(L^2(F\cap\Sigma)\) by~\eqref{eq:equal-data-laplace-tail}.
		A countable exhaustion of the faces gives these equalities almost everywhere on \(\Sigma\).
		
		Write \(a_j(x')=\sqrt{\sigma_j(x')}\) and \(A_j(x')=a_j(x')/(a_j(x')+1)\).
		Since \(\partial_{x_n}f_j=0\) on the top face, for almost every \((x',y)\in(P'\times Y)\cup(Q'\times Y_\delta)\), with \(y=(x'',x_{n-1})\), we have
		\begin{equation}\label{eq:top-face-products}
			A_1(x')f_1(y)=A_2(x')f_2(y),
			\qquad
			A_1(x')h_1(x',x'')=A_2(x')h_2(x',x'').
		\end{equation}
		By~\eqref{eq:nondegeneracy}, \(f_1\) cannot vanish almost everywhere in \(Y_\delta\), since this would give \(\psi_1=0\) by the regularity up to \(S_{n-1}\).
		By Fubini's theorem, we may fix \(y\in Y_\delta\) with \(f_1(y)\ne0\) for which the first identity in~\eqref{eq:top-face-products} holds for almost every \(x'\in Q'\).
		Thus \(A_1/A_2\) is a positive constant \(\lambda\) in \(Q'\).
		Using the first identity in \(P'\times Y\) and the second in \(Q'\times Y_\delta\) gives \(f_2=\lambda f_1\) in \(Y\) and \(h_2=\lambda h_1\) in \(Q'\times Q''\).
		Taking the one-sided derivatives of the displacement profiles yields
		\begin{equation}\label{eq:top-face-derivative}
			\psi_2=\lambda\psi_1,\qquad A_2\psi_2=A_1\psi_1.
		\end{equation}
		On \(\Sigma_{n-1}\), equality of the second coefficients and \(A_1h_1=A_2h_2\) give
		\begin{equation}\label{eq:side-face-derivative}
			A_1(x')a_1(x')\psi_1(x'')=A_2(x')a_2(x')\psi_2(x'').
		\end{equation}
		By~\eqref{eq:top-face-derivative} and~\eqref{eq:side-face-derivative}, \(A_1(a_1-a_2)\psi_1=0\) almost everywhere on \(\Sigma_{n-1}\).
		Condition~\eqref{eq:side-observation} gives \(a_1=a_2\) on a subset of this face of positive measure.
		There \(A_1=A_2>0\), so the constant \(\lambda\) equals one.
		The injectivity of \(a\mapsto a/(a+1)\) on \((0,\infty)\) now gives \(\sigma_1=\sigma_2\), and the profile identities give \(f_1=f_2\) and \(h_1=h_2\).
	\end{proof}
	
	\subsection{Recovery of \texorpdfstring{\(c\)}{c}}
	\label{subsec:general-exact-c}
	
	\begin{proof}[Proof of Theorem~\ref{thm:general-hyperbolic}]
		Applying Theorem~\ref{thm:general-hyperbolic-faces} with both full faces gives common profiles \(f,h,\sigma\).
		In particular, the left-hand side of~\eqref{eq:c-nondegeneracy} is the same for the two configurations.
		Set \(D_c=c_1^2-c_2^2\) and \(P_1=\partial_t^2-c_1^2\nabla\cdot(\sigma\nabla)\).
		Remark~\ref{rem:weight-normalization} gives a weight \(d=\kappa(d_0+M_0+1)\) satisfying~\eqref{eq:fc-geometry}.
		Suppose \(D_c\not\equiv0\).
		
		\medskip
		\noindent\textbf{Step 1. Choice of the time interval.}
		We first bound \(\ell_0\) near \(\operatorname{supp}D_c\) to leave enough time for unique continuation in Step 3.
		Along a unit-speed integral curve \(\xi\) of \(\nabla_g d_0/m_0\), we have
		\[
		(d_0\circ\xi)'=m_0\circ\xi,\qquad
		(m_0\circ\xi)'=\operatorname{Hess}_g d_0(\dot\xi,\dot\xi)\ge\lambda_0.
		\]
		Differentiating the identity \(m_0\ell_0+\lambda_0\ell_0^2/2=d_{\max}^0-d_0\) from~\eqref{eq:c-observation-time} along \(\xi\) gives
		\begin{equation}\label{eq:c-gradient-length}
			(\ell_0\circ\xi)'=
			-\frac{m_0\circ\xi+(\ell_0\circ\xi)(m_0\circ\xi)'}
			{m_0\circ\xi+\lambda_0(\ell_0\circ\xi)}\le-1.
		\end{equation}
		Thus \(\ell_0\) increases along the backward flow and cannot attain its maximum in the interior of \(K\).
		Hence \(\ell_0(x)<L_K\) for every \(x\in K\).
		Choose an open set \(O\) with \(\operatorname{supp}D_c\Subset O\Subset K\).
		Then \(L_*\coloneqq\max_{\overline O}\ell_0<L_K\le T\).

		Let \(K\Subset U\Subset\Omega\) be as in Admissibility condition~\ref{ass:general-c}.
		Set \(\delta_K=\operatorname{dist}(\overline K, \partial U)>0\) and choose \(\bar{v}\ge\max\{1,c_+\sqrt{\sigma_+}\}\).
		Fix \(t_*>0\) such that
		\begin{equation}\label{eq:c-short-time}
			\bar{v}t_*<\min\left\{\frac{\delta_K}{8}, \operatorname{dist}(\operatorname{supp}D_c, \partial O)\right\},
			\qquad t_*<\frac{1}{4}\sqrt{d_-},
			\qquad 2t_*<T-L_*.
		\end{equation}

		\medskip
		\noindent\textbf{Step 2. Construction of the difference field.}
		To obtain the \(H^2\) regularity required by Lemma~\ref{lem:identity-initial}, we localize the data and conductivity near \(K\).
		Choose \(\eta\in C_c^\infty(\mathbb{R}^n)\) with \(0\le\eta\le 1\), \(\eta=1\) on \(\{\operatorname{dist}(x,K)<\delta_K/4\}\), and \(\operatorname{supp}\eta\subset\{\operatorname{dist}(x,K)<\delta_K/2\}\).
		Set \(\widetilde{\sigma}=1+\eta(\sigma-1)\), \(\widetilde{f}=\eta f\), \(\widetilde{h}=\eta h\).
		Let \(\widetilde{u}_j\) (\(j=1,2\)) be the full-space solutions corresponding to \((c_j,\widetilde{\sigma},\widetilde{f},\widetilde{h})\).
		By Admissibility condition~\ref{ass:general-c}, standard higher-order energy estimates give
		\[
		\widetilde{u}_j\in \bigcap_{\ell=0}^3 C^\ell([0,t_*];H^{k+3-\ell}(\mathbb{R}^n)).
		\]
		By finite propagation and~\eqref{eq:c-short-time}, \(u_j=\widetilde{u}_j\) on \(N\times[0,t_*]\), where \(N=\{\operatorname{dist}(x,K)<\delta_K/8\}\).
		Set
		\begin{equation}\label{eq:c-local-source}
			R=c_2^{-2}\widetilde{u}_{2,tt}=\nabla\cdot(\widetilde{\sigma}\nabla\widetilde{u}_2) \qquad \text{in } N.
		\end{equation}
		In products with \(D_c\) we extend \(R\) by zero outside \(N\).
		Since \(k>n/2\) and \(R(0)=\nabla\cdot(\sigma\nabla f)\) on \(K\), Sobolev embedding and~\eqref{eq:c-nondegeneracy} give
		\begin{equation}\label{eq:c-local-source-bounds}
			\|R_t\|_{L^\infty(K\times(0,t_*))}\le C,
			\qquad |D_c R(0)|\ge r_0|D_c| \quad \text{a.e.\ in } K.
		\end{equation}

		The field \(V=\widetilde u_{1,t}-\widetilde u_{2,t}\) belongs to \(H^2(\mathbb{R}^n\times(0,t_*))\) and satisfies
		\begin{equation}\label{eq:c-short-V}
			V_{tt}-c_1^2\nabla\cdot(\widetilde{\sigma}\nabla V) = D_c R_t, \qquad V(0)=0, \qquad V_t(0)=D_c R(0).
		\end{equation}
		The initial data and source are supported in \(\operatorname{supp}D_c\), so finite propagation and~\eqref{eq:c-short-time} gives
		\begin{equation}\label{eq:c-V-propagation}
			\operatorname{supp} V(t)\subset\{x:\operatorname{dist}(x,\operatorname{supp} D_c)\le\bar{v}t\}\subset O,
			\qquad 0\le t\le t_*.
		\end{equation}
		Since \(\widetilde{\sigma}=\sigma\) in \(N\), we have \(P_1V = D_cR_t\).
		
		\medskip
		\noindent\textbf{Step 3. Unique continuation and control of the terminal support.}
		To use the measurements over the full interval \((0,T)\), we return to the time primitives \(z_j\) in Subsection~\ref{subsec:general-primitive} and set \(Z=z_1-z_2\).
		On \([0,t_*]\), subtracting their equations and using \(u_2=\widetilde u_2\) in \(N\) gives
		\[
		P_1 Z=D_c\int_0^t R(s)\,\mathrm{d}s,\qquad Z(0)=Z_t(0)=0.
		\]
		Integrating \(P_1V=D_cR_t\) twice and using the initial data in~\eqref{eq:c-short-V} shows that \(\int_0^t(t-s)V(s)\,\mathrm{d}s\) solves the same problem.
		Energy uniqueness therefore gives \(Z_{tt}=V\) in \(\mathbb{R}^n\times(0,t_*)\).

		By Lemma~\ref{lem:exterior-vanishing}, \(Z=0\) in \(\Omega_{\mathrm{e}}\times(0,T)\), and extending \(Z\) by zero for \(t<0\) yields an \(H^1_{\mathrm{loc}}\) solution of \(P_1 Z=0\) on every open region where \(D_c=0\) for \(t<T\).
		By Stein's extension theorem \cite[Chapter VI, Theorem 5]{stein1970singular} and Sobolev embedding, \(\sigma|_\Omega\) admits a \(C^{4,1}\) extension that remains strictly positive in a neighborhood of \(\overline{\Omega}\) under Admissibility condition~\ref{ass:general-c}.
		Replacing the exterior conductivity by this extension leaves the weak equation for \(Z\) unchanged because \(Z=0\) outside \(\overline{\Omega}\), providing an exterior open zero set on \((-\infty,T)\).
		
		Define
		\begin{equation}\label{eq:c-support-maximum}
			M=\max_{x\in\operatorname{supp} D_c}d(x),
			\qquad G=\{x\in\Omega:d(x)>M\}.
		\end{equation}
		For \(x\in G\cap O\), follow the unit gradient curve \(\xi\) starting at \(x\).
		As \(d\) increases along the curve, it stays in \(G\) until reaching \(\Gamma\).
		By~\eqref{eq:c-gradient-length} and \(\ell_0\ge0\), it must reach \(\Gamma\) within \(g\)-length \(\ell_0(x)\le L_*\).
		Fix \(L\in(L_*,T-t_*)\), which is possible by~\eqref{eq:c-short-time}.
		Since \(\operatorname{supp}D_c\Subset\Omega\), we can extend the path a short distance into \(\Omega_{\mathrm{e}}\) and smooth it in the complement of \(\operatorname{supp}D_c\) to obtain a smooth embedded path of \(g\)-length less than \(L\).
		For every \(t\in[0,t_*]\), \((t-L,t+L)\subset(-\infty,T)\), so Lemma~\ref{lem:path-uc} gives \(Z=0\) near every point of \((G\cap O)\times[0,t_*]\).
		Thus \(V=Z_{tt}=0\) on \((G\cap O)\times(0,t_*)\).
		By~\eqref{eq:c-V-propagation}, \(V\) also vanishes outside \(O\).
		Consequently, by continuity,
		\begin{equation}\label{eq:c-V-weight-support}
			\operatorname{supp} V(t),\ \operatorname{supp} V_t(t),\ \operatorname{supp}\nabla V(t)
			\subset\{x\in\overline{\Omega}:d(x)\le M\},
			\qquad 0\le t\le t_*.
		\end{equation}
		
		\medskip
		\noindent\textbf{Step 4. Carleman estimate and uniqueness of \(c\).}
		Set \(a=1/2\) and \(\Phi=d-at^2\).
		By Step 2, and~\eqref{eq:c-V-weight-support}, we can apply Lemma~\ref{lem:identity-initial} with \(c=c_1\), \(t_+=t_*\) and \(M\) as in~\eqref{eq:c-support-maximum}.
		Since \(M-at_*^2\ge d_- - t_*^2/2 > 0\) by~\eqref{eq:c-short-time}, the estimate~\eqref{eq:fc-initial-velocity} gives, for all sufficiently large \(\tau\),
		\begin{equation}\label{eq:initial-energy}
			\int_\Omega \mathrm{e}^{2\tau d}|D_cR(0)|^2\,\mathrm{d}x
			\le C\int_0^{t_*}\int_\Omega \mathrm{e}^{2\tau\Phi}D_c^2|R_t|^2\,\mathrm{d}x\,\mathrm{d}t
			+C\tau^3\mathrm{e}^{2\tau(M-at_*^2)}.
		\end{equation}
		Set \(A_\tau=\int_\Omega \mathrm{e}^{2\tau d}D_c^2\,\mathrm{d}x\).
		It follows from~\eqref{eq:c-local-source-bounds} and \(\int_0^{t_*}\mathrm{e}^{-2\tau at^2}\,\mathrm{d}t\le C\tau^{-1/2}\) that
		\[
		r_0^2 A_\tau \le C\tau^{-1/2}A_\tau + C\tau^3\mathrm{e}^{2\tau(M-at_*^2)}.
		\]
		Absorbing the first term on the right yields
		\begin{equation}\label{eq:c-top-support-upper}
			A_\tau \le C\tau^3\mathrm{e}^{2\tau(M-at_*^2)}.
		\end{equation}
		Since \(D_c\) is continuous and not identically zero, the definition of \(M\) implies
		\[
		I_0\coloneqq \int_{\{d>M-at_*^2/2\}}D_c^2\,\mathrm{d}x>0.
		\]
		Then~\eqref{eq:c-top-support-upper} gives \(\mathrm{e}^{2\tau(M-at_*^2/2)}I_0\le A_\tau\le C\tau^3\mathrm{e}^{2\tau(M-at_*^2)}\), forcing \(I_0\le C\tau^3\mathrm{e}^{-\tau at_*^2}\to 0\) as \(\tau\to\infty\), a contradiction.
		Thus \(D_c=0\) and \(c_1=c_2\).
	\end{proof}
	
	\section{Continuation of parabolic and Schr\"odinger boundary data}
	\label{sec:parabolic}

	Analyticity of the heat semigroup allows continuation from discrete observations.
	For the Schr\"odinger equation, we use semiboundedness of the Hamiltonian to continue time increments of the boundary trace of the primitive.
	
	We work under the baseline assumptions stated in Subsubsection~\ref{subsec:continuation-results} for~\eqref{eq:intro-heat} and~\eqref{eq:intro-schrodinger}.
	All Hilbert and Sobolev spaces are over \(\mathbb{C}\) (complexifying the real parabolic model).
	For \(v\in H^2(\mathbb{R}^n)\), the interior and exterior spatial traces agree by density, and both \(\gamma v\in H^{1/2}(\Gamma)\) and \(\partial_\nu v\coloneqq \nu\cdot\gamma(\nabla v)\in L^2(\Gamma)\) are bounded on \(H^2(\mathbb{R}^n)\).
	
	\subsection{The parabolic equation}
	\label{subsec:parabolic}
	
	\begin{lemma}\label{lem:analytic-semigroup}
		Let \(\mathcal{H},\mathcal{Y}\) be complex Hilbert spaces, let \(A\) be a nonnegative self-adjoint operator on \(\mathcal{H}\), and let \(B\colon D(A)\to\mathcal{Y}\) be bounded in the graph norm.
		For \(F\in\mathcal{H}\), the function \(v(t)=B\mathrm{e}^{-tA}F\) is analytic on \((0,\infty)\).
		If \(v(t_k)=0\) at distinct positive times satisfying~\eqref{eq:heat-sampling}, then \(v(t)=0\) for all \(t>0\).
	\end{lemma}
	
	\begin{proof}
		The semigroup orbit is holomorphic in the graph norm for \(\operatorname{Re} z>0\)~\cite[Section~II.4, Theorem~4.6 and Corollary~4.7]{engel2000one}.
		Since \(\sup_{\lambda\ge0}\lambda\mathrm{e}^{-\lambda\operatorname{Re} z}\le{(\operatorname{Re} z)}^{-1}\), the spectral theorem gives
		\[
		\|v(z)\|_{\mathcal{Y}}\le C\bigl(1+{(\operatorname{Re} z)}^{-1}\bigr)\|F\|_{\mathcal{H}},
		\qquad \operatorname{Re} z>0.
		\]

		We first consider a bounded scalar function \(G\), holomorphic on the right half-plane and continuous on its closure, with distinct real zeros \(w_k\ge1/2\) such that \(\sum_k w_k^{-1}=\infty\).
		For each \(N\), the function
		\[
		G(w)\prod_{k=1}^N\frac{w+w_k}{w-w_k}
		\]
		has removable singularities at the \(w_k\).
		Each factor has modulus one on the imaginary axis and tends to one at infinity.
		Applying the maximum modulus principle on right half-disks and letting their radii tend to infinity gives, for \(0<x<1/2\),
		\[
		|G(x)|\le\|G\|_\infty\prod_{k=1}^N\frac{w_k-x}{w_k+x}
		\le\|G\|_\infty\exp\left(-2x\sum_{k=1}^N w_k^{-1}\right).
		\]
		Hence \(G\) vanishes identically by the identity theorem.

		Fix a continuous linear functional \(\Lambda\) on \(\mathcal{Y}\) and put \(\zeta=w+1/2\).
		For \(\operatorname{Re} w\ge0\), the two functions
		\[
		G_1(w)=\Lambda(v(\zeta)),\qquad
		G_2(w)=\zeta^{-2}\Lambda(v(1/\zeta))
		\]
		are bounded by the preceding estimate, since \(\operatorname{Re}(1/\zeta)=(\operatorname{Re}\zeta)/|\zeta|^2\).
		By~\eqref{eq:heat-sampling}, either \(\sum_{t_k\ge1}t_k^{-1}=\infty\) or \(\sum_{t_k<1}t_k=\infty\).
		In the first case apply the scalar argument to \(G_1\) at \(w_k=t_k-1/2\), and in the second to \(G_2\) at \(w_k=t_k^{-1}-1/2\), restricting to the indicated subsequence.
		In either case \(\Lambda(v(t))\) vanishes on an interval and hence for all \(t>0\).
		Since \(\Lambda\) is arbitrary, \(v\) vanishes identically.
	\end{proof}
	
	By Section~\ref{sec:forward}, for~\eqref{eq:intro-heat}, \(A_\mu=-\mu\Delta\) is nonnegative and self-adjoint on \(\mathcal{H}_{\mu^{-1}}=L^2(\mathbb{R}^n;\mu^{-1}\,\mathrm{d}x)\) with \(D(A_\mu)=H^2(\mathbb{R}^n)\) (equivalent graph norm), and \(u(t)=\mathrm{e}^{-tA_\mu}f\in C([0,\infty);\mathcal{H}_{\mu^{-1}})\cap C^\infty((0,\infty);H^2(\mathbb{R}^n))\) satisfies \(\partial_t(\gamma z)=\gamma u\) on \((0,\infty)\).
	
	\begin{proof}[Proof of Theorem~\ref{thm:parabolic}]
		On \(\mathcal{H}=\mathcal{H}_{\mu_1^{-1}}\oplus\mathcal{H}_{\mu_2^{-1}}\), set \(A=A_{\mu_1}\oplus A_{\mu_2}\) and \(B(w_1,w_2)=\gamma(w_1-w_2)\).
		Then \(B\colon D(A)=H^2(\mathbb{R}^n)\oplus H^2(\mathbb{R}^n)\to H^{1/2}(\Gamma)\) is bounded.
		The samples give \(B\mathrm{e}^{-t_k A}(f_1,f_2)=0\) for every \(k\).
		Lemma~\ref{lem:analytic-semigroup} therefore gives \(\gamma u_1(t)=\gamma u_2(t)\) for all \(t>0\).
		
		Put \(w=u_1-u_2\).
		In \(\Omega_{\mathrm{e}}\times(0,\infty)\), \(w\) satisfies \(\partial_t w-\Delta w=0\) with \(w(t)|_{\Omega_{\mathrm{e}}}\in H^1_0(\Omega_{\mathrm{e}})\) for \(t>0\) and \(\|w(t)\|_{L^2(\Omega_{\mathrm{e}})}\to 0\) as \(t\downarrow 0\).
		Testing against \(\overline{w}\) on \([\varepsilon,t]\) (\(0<\varepsilon<t\)) and taking real parts yields
		\[
		\|w(t)\|_{L^2(\Omega_{\mathrm{e}})}^2
		+2\int_\varepsilon^t \|\nabla w(s)\|_{L^2(\Omega_{\mathrm{e}})}^2\,\mathrm{d}s
		=\|w(\varepsilon)\|_{L^2(\Omega_{\mathrm{e}})}^2.
		\]
		Letting \(\varepsilon\downarrow 0\) gives \(w(t)|_{\Omega_{\mathrm{e}}}=0\) for every \(t>0\).
		Since \(w(t)\in H^2(\mathbb{R}^n)\), the interior and exterior traces of \(\nabla w(t)\) agree, so \(\partial_\nu w(t)=0\) in \(L^2(\Gamma)\) for all \(t>0\).
	\end{proof}
	
	\subsection{The Schr\"odinger equation}
	\label{subsec:schrodinger}
	
	\begin{lemma}\label{lem:schrodinger-continuation}
		Let \(\mathcal{H},\mathcal{Y}\) be complex Hilbert spaces, let \(H\) be self-adjoint on \(\mathcal{H}\) and bounded from below, and let \(B\in\mathcal{L}(\mathcal{H},\mathcal{Y})\).
		For \(F\in\mathcal{H}\), suppose \(B\mathrm{e}^{-\mathrm{i}tH}F=0\) for almost every \(t\) in a measurable set of positive measure.
		Then \(B\mathrm{e}^{-\mathrm{i}tH}F=0\) for all \(t\in\mathbb{R}\).
	\end{lemma}
	
	\begin{proof}
		Applying~\cite[Theorem~2]{hegerfeldt1998instantaneous} to the bounded positive operator \(B^*B\), the quantity
		\[
		\|B\mathrm{e}^{-\mathrm{i}tH}F\|_{\mathcal{Y}}^2=\langle \mathrm{e}^{-\mathrm{i}tH}F, B^*B\mathrm{e}^{-\mathrm{i}tH}F\rangle
		\]
		either vanishes for all \(t\in\mathbb{R}\) or is nonzero for almost every \(t\in\mathbb{R}\).
		The hypothesis excludes the second possibility.
	\end{proof}
	
	By Section~\ref{sec:forward}, for~\eqref{eq:intro-schrodinger}, \(H_V=-\Delta+V\) is self-adjoint on \(L^2(\mathbb{R}^n)\) with domain \(H^2(\mathbb{R}^n)\) and bounded below, and the mild solution \(u(t)=\mathrm{e}^{-\mathrm{i}tH_V}f\in C(\mathbb{R};L^2(\mathbb{R}^n))\) has time primitive \(z(t)=\int_0^t u(s)\,\mathrm{d}s\in C(\mathbb{R};H^2(\mathbb{R}^n))\cap C^1(\mathbb{R};L^2(\mathbb{R}^n))\) satisfying \(z(0)=0\) and \(H_V z=\mathrm{i}(u-f)\).
	The distributional Cauchy traces are defined by \(\gamma u=\partial_t(\gamma z)\in\mathcal{D}'(\mathbb{R};H^{1/2}(\Gamma))\) and \(\partial_\nu u=\partial_t(\nu\cdot\gamma(\nabla z))\in\mathcal{D}'(\mathbb{R};L^2(\Gamma))\).
	
	\begin{proof}[Proof of Theorem~\ref{thm:schrodinger}]
		Set \(Z=z_1-z_2\), \(\mathcal{H}=L^2(\mathbb{R}^n)\oplus L^2(\mathbb{R}^n)\), and \(H=H_{V_1}\oplus H_{V_2}\).
		Write \(B(w_1,w_2)=\gamma(w_1-w_2)\).
		Under~\textup{(i)}, the definition of the weak Dirichlet trace gives
		\begin{equation}\label{eq:schrodinger-finite-observation}
			\partial_t\gamma Z=0 \quad\text{in }\mathcal{D}'(\mathcal{I};H^{1/2}(\Gamma)).
		\end{equation}
		Thus \(\gamma Z\) is constant on \(\mathcal{I}\) by continuity, so~\textup{(ii)} holds with \(E=\mathcal{I}\).

		Under~\textup{(ii)}, by Fubini's theorem, we may restrict \(E\) to a bounded subset of positive measure on which \(\gamma Z\) is constant.
		Continuity of translations in \(L^1(\mathbb{R})\) applied to \(\chi_E\) gives \(|E\cap(E-h)|>0\) for all sufficiently small \(h>0\).
		For each such \(h\), the group property gives \(z_j(t+h)-z_j(t)=\mathrm{e}^{-\mathrm{i}tH_{V_j}}z_j(h)\).
		Since \(B\) is bounded in the graph norm of \(H\), \(B{(H+\mathrm{i})}^{-1}\) is bounded from \(\mathcal{H}\) to \(H^{1/2}(\Gamma)\).
		Using \(z_j(h)\in D(H_{V_j})\) and the commutativity of the resolvent with the unitary group, we obtain
		\[
		\gamma Z(t+h)-\gamma Z(t)
		=B{(H+\mathrm{i})}^{-1}\mathrm{e}^{-\mathrm{i}tH}
		(H+\mathrm{i})\bigl(z_1(h),z_2(h)\bigr).
		\]
		The left-hand side vanishes on \(E\cap(E-h)\), so Lemma~\ref{lem:schrodinger-continuation} gives its vanishing for all real \(t\).
		Partitioning any interval into sufficiently short subintervals shows that \(\gamma Z\) is constant on \(\mathbb{R}\).
		This constant vanishes since \(Z(0)=0\).

		Under~\textup{(iii)}, choose \(b>1+\max_j\|V_j\|_\infty\).
		For \(w\in H^2(\mathbb{R}^n)\) we have
		\[
		\|{(H_{V_j}+b)}^{1/2}w\|_{L^2(\mathbb{R}^n)}^2
		=\|\nabla w\|_{L^2(\mathbb{R}^n)}^2+\int_{\mathbb{R}^n}(V_j+b)|w|^2\,\mathrm{d}x
		\asymp\|w\|_{H^1(\mathbb{R}^n)}^2.
		\]
		By spectral truncation, \(D(H_{V_j})\) is a core for \({(H_{V_j}+b)}^{1/2}\).
		Completing in the displayed norm gives \(D({(H_{V_j}+b)}^{1/2})=H^1(\mathbb{R}^n)\), so the group orbits in~\textup{(iii)} are continuous in \(H^1\).
		Thus \(B{(H+b)}^{-1/2}\) is bounded on \(\mathcal{H}\) with values in \(H^{1/2}(\Gamma)\).
		Applying Lemma~\ref{lem:schrodinger-continuation} to this operator and \({(H+b)}^{1/2}(f_1,f_2)\) gives \(\gamma u_1(t)=\gamma u_2(t)\) for all real \(t\).
		Thus \(\gamma Z=0\).

		We have now shown that \(\gamma Z=0\) on \(\mathbb{R}\) in all three cases.
		Restricting \(H_{V_j}z_j=\mathrm{i}(u_j-f_j)\) to \(\Omega_{\mathrm{e}}\), where \(V_j=f_j=0\), gives \(\mathrm{i}\partial_t Z+\Delta Z=0\) in \(\Omega_{\mathrm{e}}\times\mathbb{R}\), with \(Z(t)|_{\Omega_{\mathrm{e}}}\in H^1_0(\Omega_{\mathrm{e}})\).
		Hence
		\[
		\frac{\mathrm{d}}{\mathrm{d}t}\|Z(t)\|_{L^2(\Omega_{\mathrm{e}})}^2
		=2\operatorname{Re}\int_{\Omega_{\mathrm{e}}} \mathrm{i}\Delta Z(t)\,\overline{Z(t)}\,\mathrm{d}x
		=2\operatorname{Re}\bigl(-\mathrm{i}\|\nabla Z(t)\|_{L^2(\Omega_{\mathrm{e}})}^2\bigr)=0,
		\]
		so \(Z(t)|_{\Omega_{\mathrm{e}}}=0\) for all real \(t\) since \(Z(0)=0\).
		As \(Z(t)\in H^2(\mathbb{R}^n)\), the exterior traces give \(\gamma Z(t)=0\) and \(\partial_\nu Z(t)=0\) for every \(t\in\mathbb{R}\).
		Taking distributional time derivatives proves the assertion.
	\end{proof}
	
	\begin{proof}[Proof of Corollary~\ref{cor:other-evolutions-recovery}]
		In part~\textup{(i)}, Theorem~\ref{thm:parabolic} extends equality at the sampling times to every \(t>0\).
		The joint uniqueness result~\cite[Theorem~2.9]{chen2026determining} then yields \(f_1=f_2\) in \(\Omega\) and \(\mu_1=\mu_2\) on \(\operatorname{supp}f_1\).
		In part~\textup{(ii)}, restrict the weak Dirichlet equality in Theorem~\ref{thm:schrodinger} to \((0,\infty)\).
		This gives precisely the measurement equality in~\cite[Subsubsection~7.2.1]{chen2026determining}, so~\cite[Theorem~2.10]{chen2026determining} gives \(f_1=f_2\) in \(\Omega\) and \(V_1=V_2\) on \(\operatorname{supp}f_1\).
	\end{proof}
	
	\begin{remark}\label{rem:other-evolutions}
		The same argument applies to any admissible class on which the full Dirichlet trace for \(t>0\) uniquely determines the initial data and the coefficient on a prescribed recovery set.
		The samples in Theorem~\ref{thm:parabolic} or any of the observations in Theorem~\ref{thm:schrodinger} suffice for the same recovery on that set.
	\end{remark}
	
	\appendix
	\section{Carleman estimates on a fixed domain}
	\label{app:fixed-carleman}
	
	Following the multiplier framework of~\cite{triggiani2002carleman}, we establish a Riemannian Carleman estimate on a bounded Lipschitz domain \(\Omega\).
	We combine it with a weighted energy identity to estimate the initial velocity.
	We use this estimate on a fixed observation interval in Subsection~\ref{sec:carleman} and on the short interval \([0,t_*]\) in Subsection~\ref{subsec:general-exact-c}.
	
	Let \(c,\sigma\in C^2(\overline{\Omega})\) be positive and bounded away from zero, and set
	\begin{equation}\label{eq:fc-operators}
		s=c\sqrt{\sigma}, \qquad g=s^{-2}\,\mathrm{d}x^2, \qquad
		P=\partial_t^2-c^2\nabla\cdot(\sigma\nabla), \qquad
		P_0=\partial_t^2-\Delta_g.
	\end{equation}
	Suppose \(d\in C^3(\overline{\Omega})\) satisfies
	\begin{equation}\label{eq:fc-geometry}
		\operatorname{Hess}_g d\ge 2g, \qquad
		|\nabla_g d|_g^2\ge 4d, \qquad
		0<d_-\le d\le d_+.
	\end{equation}

	\begin{remark}\label{rem:weight-normalization}
	The geometric conditions~\eqref{eq:joint-weight} and~\eqref{eq:c-convexity} imply~\eqref{eq:fc-geometry} after a suitable normalization.
	Indeed, setting
	\[
		d=\kappa(d_0+M_0+1),\qquad
		\kappa=\max\left\{
			\frac{2}{\lambda_0},
			\frac{4(2M_0+1)}{\lambda_0^2}
		\right\},
	\]
	\eqref{eq:fc-geometry} holds with
	\(d_-=\kappa\) and \(d_+=\kappa(2M_0+1)\), and \(\|d\|_{C^3(\overline{\Omega})}\) is bounded in terms of \(M_0\) and \(\lambda_0\).
	\end{remark}
	
	\begin{remark}\label{rem:tatpat-carleman-geometry}
		In the TAT/PAT case \(\sigma\equiv 1\), the conformal metric \(g=c^{-2}\,\mathrm{d}x^2\) satisfies \(|\xi|_g^2=c^{-2}|\xi|^2\), \(|\nabla_g d|_g^2=c^2|\nabla d|^2\), and
		\[
		\operatorname{Hess}_g d(\xi,\xi)
		=\nabla^2 d(\xi,\xi)+2(\nabla\log c\cdot\xi)(\nabla d\cdot\xi)-(\nabla\log c\cdot\nabla d)|\xi|^2.
		\]
		Hence~\eqref{eq:fc-geometry} holds in Euclidean norms whenever
		\[
		\inf_{x\in\overline{\Omega}}\lambda_{\min}(\nabla^2 d(x))
		\ge 2c_-^{-2}+3\|\nabla\log c\|_{L^\infty(\Omega)}\|\nabla d\|_{L^\infty(\Omega)},
		\qquad
		c_-^2\min_{\overline{\Omega}}\frac{|\nabla d|^2}{d}\ge 4.
		\]
	\end{remark}
	
	By the conformal Laplacian formula,
	\begin{align}
		\Delta_g V &= s^2\Delta V + (2-n)s\nabla s\cdot\nabla V, \notag\\
		PV=F &\iff P_0 V = F + \beta\cdot\nabla V,
		\qquad \beta=(n-2)c\sigma\nabla c + \frac{n}{2}c^2\nabla\sigma.
		\label{eq:fc-drift}
	\end{align}
	The Riemannian volume element and gradient norm are given by
	\begin{equation}\label{eq:fc-measures}
		\mathrm{d}\mu_g=s^{-n}\,\mathrm{d}x, \qquad
		|\nabla_g V|_g^2=s^2|\nabla V|^2.
	\end{equation}
	In particular, the Riemannian and Euclidean energies are equivalent, and
	\begin{equation}\label{eq:fc-drift-bound}
		|\beta\cdot\nabla V|^2 \le \|\beta/s\|_{L^\infty(\Omega)}^2|\nabla_g V|_g^2.
	\end{equation}
	
	Fix \(T_*>0\) and \(a\in(0,1)\).
	For \(I=[t_-,t_+]\subset[-T_*,T_*]\) with \(t_-<t_+\), set \(\Phi(x,t)=d(x)-at^2\) and \(Q_I=\Omega\times(t_-,t_+)\).
	For a real field \(V\) and \(\tau\ge 1\), define
	\begin{equation}\label{eq:fc-conjugated-variables}
		v=\mathrm{e}^{\tau\Phi}V, \qquad H=\nabla_g d, \qquad
		b=\Phi_t^2-|H|_g^2, \qquad k=\Delta_g d-2,
	\end{equation}
	the temporal flux
	\begin{equation}\label{eq:fc-temporal-flux}
		J_\tau[V](t)=\int_\Omega\bigl[
		-2\tau\Phi_t(v_t^2+|\nabla_g v|_g^2)
		+4\tau v_t\langle H,\nabla_g v\rangle_g
		+2\tau k v v_t - 2\tau^3 b\Phi_t v^2
		\bigr](x,t)\,\mathrm{d}\mu_g,
	\end{equation}
	and the energy
	\begin{equation}\label{eq:fc-energy}
		E_V(t)=\int_\Omega\bigl(|V|^2+|V_t|^2+c^2\sigma|\nabla V|^2\bigr)(x,t)\,\mathrm{d}x.
	\end{equation}
	For a complex field \(V\), we define \(J_\tau[V]=J_\tau[\operatorname{Re}V]+J_\tau[\operatorname{Im}V]\) and sum the quadratic energies over the real and imaginary parts.
	
	\begin{lemma}\label{lem:fixed-carleman}
		Under~\eqref{eq:fc-operators}--\eqref{eq:fc-geometry}, let \(V\in H^2(Q_I)\) have vanishing lateral traces of \(V\), \(V_t\) and \(\nabla V\).
		Then there exist constants \(C>0\) and \(\tau_0\ge 1\), depending only on \(\Omega,n,T_*,a,d_-,\|d\|_{C^3}\) and the positive bounds and \(C^2\) norms of \(c,\sigma\) (and independent of \(V,\tau,t_\pm\)), such that for all \(\tau\ge\tau_0\),
		\begin{equation}\label{eq:fc-general-estimate}
			\begin{aligned}
				&\tau\int_{Q_I}\mathrm{e}^{2\tau\Phi}\bigl(|V_t|^2+c^2\sigma|\nabla V|^2\bigr)\,\mathrm{d}x\,\mathrm{d}t
				+\tau^3\int_{Q_I\cap\{\Phi\ge0\}}\mathrm{e}^{2\tau\Phi}|V|^2\,\mathrm{d}x\,\mathrm{d}t \\
				&\quad\le C\biggl(
				\int_{Q_I}\mathrm{e}^{2\tau\Phi}|PV|^2\,\mathrm{d}x\,\mathrm{d}t
				+\tau^3\int_{Q_I}|V|^2\,\mathrm{d}x\,\mathrm{d}t
				+|J_\tau[V](t_-)|+|J_\tau[V](t_+)|\biggr).
			\end{aligned}
		\end{equation}
		Moreover, if \(V(t),V_t(t),\nabla V(t)\) are supported in \(\{d\le M\}\) at some \(t\in I\), then
		\begin{equation}\label{eq:fc-supported-flux}
			|J_\tau[V](t)| \le C\tau^3\mathrm{e}^{2\tau(M-at^2)}E_V(t),
		\end{equation}
		and if \(0\in I\) with \(V(0)=0\), then \(J_\tau[V](0)=0\).
	\end{lemma}
	
	\begin{proof}
		It suffices to treat real fields, as the complex case follows by adding the real- and imaginary-part identities before estimating the fluxes.
		
		\medskip
		\noindent\textbf{Step 1: The conjugated identity.}
		With metric \(g\) and \(v,H,b,k\) from~\eqref{eq:fc-conjugated-variables}, set
		\[
		A=v_{tt}-\Delta_g v+\tau^2 b v,
		\qquad
		B=-2\tau\Phi_t v_t+2\tau\langle H,\nabla_g v\rangle_g+\tau k v.
		\]
		Since \(\Phi_{tt}=-2a\), conjugation gives
		\begin{equation}\label{eq:fc-conjugation}
			\mathrm{e}^{\tau\Phi}P_0 V = A + B + 2\tau(1+a)v.
		\end{equation}
		Let \(J\) be the integrand of~\eqref{eq:fc-temporal-flux} and define
		\begin{equation}\label{eq:fc-spatial-flux}
			K=-2\tau H v_t^2 + 4\tau\Phi_t v_t\nabla_g v - 4\tau\langle H,\nabla_g v\rangle_g\nabla_g v
			+2\tau H|\nabla_g v|_g^2 - 2\tau k v\nabla_g v + 2\tau^3 b H v^2.
		\end{equation}
		Pairing \(v_{tt},-\Delta_g v,\tau^2 b v\) with \(2B\) and using \(k-\Delta_g d=-2\) and \(\mathrm{d}_x b=-2\operatorname{Hess}_g d(H,\cdot)\), the following identity holds a.e.
		\begin{equation}\label{eq:fc-pointwise-identity}
			\begin{aligned}
				2AB={}&\partial_t J + \operatorname{div}_g K + 4\tau(1-a)v_t^2
				+4\tau\operatorname{Hess}_g d(\nabla_g v,\nabla_g v)
				-4\tau(1+a)|\nabla_g v|_g^2 \\
				&+2\tau v\langle\nabla_g k,\nabla_g v\rangle_g + 2\tau^3\mathcal{D}v^2,
			\end{aligned}
		\end{equation}
		where
		\begin{equation}\label{eq:fc-cubic-coefficient}
			\mathcal{D}=2\operatorname{Hess}_g d(H,H)+(2a+2)|H|_g^2-(6a+2)\Phi_t^2.
		\end{equation}
		By~\eqref{eq:fc-geometry}, the kinetic terms in~\eqref{eq:fc-pointwise-identity} are bounded below by
		\begin{equation}\label{eq:fc-kinetic-positive}
			4\tau(1-a)\bigl(v_t^2+|\nabla_g v|_g^2\bigr).
		\end{equation}
		On \(\{\Phi\ge 0\}\), we have \(\Phi_t^2=4a^2t^2\le 4ad\), so~\eqref{eq:fc-geometry} gives
		\begin{equation}\label{eq:fc-cubic-positive}
			\mathcal{D}
			\ge (6+2a)|H|_g^2-(6a+2)\Phi_t^2
			\ge 24(1-a^2)d \ge 24(1-a^2)d_- > 0,
		\end{equation}
		while \(\mathcal{D}\) and \(\nabla_g k\) are uniformly bounded on \(\Omega\times[-T_*,T_*]\).
		
		\medskip
		\noindent\textbf{Step 2: Weighted estimate and temporal fluxes.}
		By Young's inequality,
		\[
		|2\tau v\langle\nabla_g k,\nabla_g v\rangle_g|\le \tau(1-a)|\nabla_g v|_g^2+C\tau v^2,
		\]
		and by~\eqref{eq:fc-conjugation}, \(2AB\le 2\mathrm{e}^{2\tau\Phi}|P_0 V|^2+C\tau^2 v^2\).
		Since \(V\in H^2(Q_I)\), the fluxes \(J\) and \(K\) have weak first derivatives in \(L^1(Q_I)\). The vanishing lateral traces of \(V\), \(V_t\) and \(\nabla V\) force the \(L^1(\partial\Omega)\) trace of \(K\) to vanish for a.e.\ \(t\in I\).
		Integrating~\eqref{eq:fc-pointwise-identity} over \(Q_I\) using the Gauss--Green formula, absorbing the lower-order \(v^2\) terms on \(\{\Phi\ge 0\}\) for large \(\tau\) via~\eqref{eq:fc-cubic-positive}, and bounding the \(\{\Phi<0\}\) contribution by \(C\tau^3\|V\|_{L^2(Q_I)}^2\), we obtain
		\begin{equation}\label{eq:fc-conjugated-estimate}
			\begin{aligned}
				&\tau\int_{Q_I}\bigl(v_t^2+|\nabla_g v|_g^2\bigr)\,\mathrm{d}\mu_g\,\mathrm{d}t
				+\tau^3\int_{Q_I\cap\{\Phi\ge 0\}}v^2\,\mathrm{d}\mu_g\,\mathrm{d}t \\
				&\quad\le C\biggl(
				\int_{Q_I}\mathrm{e}^{2\tau\Phi}|P_0 V|^2\,\mathrm{d}\mu_g\,\mathrm{d}t
				+\tau^3\int_{Q_I}V^2\,\mathrm{d}\mu_g\,\mathrm{d}t
				+|J_\tau[V](t_-)|+|J_\tau[V](t_+)|\biggr).
			\end{aligned}
		\end{equation}
		Using \(v_t=\mathrm{e}^{\tau\Phi}(V_t+\tau\Phi_t V)\), \(\nabla_g v=\mathrm{e}^{\tau\Phi}(\nabla_g V+\tau HV)\),~\eqref{eq:fc-drift}--\eqref{eq:fc-drift-bound} (absorbing the drift term for large \(\tau\)), we pass from~\eqref{eq:fc-conjugated-estimate} to~\eqref{eq:fc-general-estimate}.

		Expanding \(v_t,\nabla_g v\) in~\eqref{eq:fc-temporal-flux} yields
		\begin{equation}\label{eq:fc-endpoint-density-bound}
			|J_\tau[V](t)|
			\le C\tau^3\int_\Omega \mathrm{e}^{2\tau\Phi(x,t)}\bigl(V^2+V_t^2+c^2\sigma|\nabla V|^2\bigr)(x,t)\,\mathrm{d}x,
		\end{equation}
		proving~\eqref{eq:fc-supported-flux}.
		At \(t=0\), if \(V=0\), then \(v=0\), \(\nabla_g v=0\), and \(\Phi_t=0\). Hence \(J_\tau[V](0)=0\) directly from~\eqref{eq:fc-temporal-flux}.
	\end{proof}
	
	\begin{lemma}\label{lem:identity-initial}
		Under the assumptions in Lemma~\ref{lem:fixed-carleman} with \(I=[0,t_+]\), assume that \(V(\cdot,0)=0\).
		Then, for every \(\tau>0\),
		\begin{equation}\label{eq:identity}
			\begin{aligned}
				\int_\Omega \mathrm{e}^{2\tau d(x)} c^{-2}(x) |V_t(x,0)|^2\,\mathrm{d}x
				={}& 4a\tau \int_0^{t_+}\int_\Omega t\mathrm{e}^{2\tau\Phi}\bigl(c^{-2}|V_t|^2+\sigma|\nabla V|^2\bigr)\,\mathrm{d}x\,\mathrm{d}t \\
				&+ 4\tau \operatorname{Re}\int_0^{t_+}\int_\Omega \mathrm{e}^{2\tau\Phi}\sigma\overline{V_t}\nabla d\cdot\nabla V\,\mathrm{d}x\,\mathrm{d}t \\
				&- 2\operatorname{Re}\int_0^{t_+}\int_\Omega \mathrm{e}^{2\tau\Phi} c^{-2}\overline{V_t}PV\,\mathrm{d}x\,\mathrm{d}t \\
				&+ \int_\Omega \mathrm{e}^{2\tau\Phi(x,t_+)}\bigl(c^{-2}|V_t|^2+\sigma|\nabla V|^2\bigr)(x,t_+)\,\mathrm{d}x.
			\end{aligned}
		\end{equation}
		Moreover, if \(V(t_+),V_t(t_+),\nabla V(t_+)\) are supported in \(\{d\le M\}\), then for all \(\tau\ge\tau_0\),
		\begin{equation}\label{eq:fc-initial-velocity}
			\int_\Omega \mathrm{e}^{2\tau d}|V_t(0)|^2\,\mathrm{d}x
			\le C\int_0^{t_+}\int_\Omega \mathrm{e}^{2\tau\Phi}|PV|^2\,\mathrm{d}x\,\mathrm{d}t
			+C\tau^3\mathrm{e}^{2\tau\max\{0,M-at_+^2\}}\sup_{0\le t\le t_+}E_V(t).
		\end{equation}
		The constants \(C\) and \(\tau_0\) depend only on the quantities listed in Lemma~\ref{lem:fixed-carleman}.
	\end{lemma}
	
	\begin{proof}
		Define \(\mathcal{E}(t)=\int_\Omega \mathrm{e}^{2\tau\Phi}(c^{-2}|V_t|^2+\sigma|\nabla V|^2)\,\mathrm{d}x\).
		Since \(V\in H^2(Q_I)\) and \(V_t=0\) on \(\Gamma\times I\), we have \(V_t\in L^2(I;H_0^1(\Omega))\). Testing \(c^{-2}V_{tt}-\nabla\cdot(\sigma\nabla V)=c^{-2}PV\) against \(\mathrm{e}^{2\tau\Phi}\overline{V_t}\in H_0^1(\Omega)\), taking real parts, and using \(\Phi_t=-2at\) and \(\nabla\Phi=\nabla d\) gives
		\[
		\begin{aligned}
			\mathcal{E}'(t)
			={}& -4a\tau t\int_\Omega \mathrm{e}^{2\tau\Phi}\bigl(c^{-2}|V_t|^2+\sigma|\nabla V|^2\bigr)\,\mathrm{d}x \\
			& -4\tau\operatorname{Re}\int_\Omega \mathrm{e}^{2\tau\Phi}\sigma\overline{V_t}\nabla d\cdot\nabla V\,\mathrm{d}x
			+2\operatorname{Re}\int_\Omega \mathrm{e}^{2\tau\Phi} c^{-2}\overline{V_t}PV\,\mathrm{d}x.
		\end{aligned}
		\]
		Since \(V(0)=0\) and \(\Phi(x,0)=d(x)\), substituting this into
		\[
		\mathcal{E}(0)=\mathcal{E}(t_+)-\int_0^{t_+}\mathcal{E}'(t)\,\mathrm{d}t
		\]
		proves~\eqref{eq:identity}.

		To prove~\eqref{eq:fc-initial-velocity}, let \(\tau_0\ge1\) as in Lemma~\ref{lem:fixed-carleman} and \(\tau\ge\tau_0\).
		Using \(0\le t\le T_*\), the coefficient bounds and Young's inequality, we bound the first three terms on the right of~\eqref{eq:identity} in absolute value by
		\[
			C\tau\int_{Q_I}\mathrm{e}^{2\tau\Phi}\bigl(|V_t|^2+c^2\sigma|\nabla V|^2\bigr)\,\mathrm{d}x\,\mathrm{d}t
			+C\int_{Q_I}\mathrm{e}^{2\tau\Phi}|PV|^2\,\mathrm{d}x\,\mathrm{d}t.
		\]
		Apply~\eqref{eq:fc-general-estimate} to the first integral, using \(J_\tau[V](0)=0\) and \(\int_{Q_I}|V|^2\,\mathrm{d}x\,\mathrm{d}t\le T_*\sup_{t\in I}E_V(t)\).
		On the terminal support, \(\Phi(x,t_+)\le M-at_+^2\).
		Thus both the last term in~\eqref{eq:identity} and the terminal flux in~\eqref{eq:fc-supported-flux} are bounded by \(C\tau^3\mathrm{e}^{2\tau(M-at_+^2)}E_V(t_+)\).
		Combining these bounds and using the positive lower bound for \(c^{-2}\) on the left of~\eqref{eq:identity} gives~\eqref{eq:fc-initial-velocity}.
	\end{proof}
	
	\section*{Statements and declarations}

	\noindent\textbf{Acknowledgments.} L.~Chen was supported in part by the National Natural Science Foundation of China (Grant No.~12622108), Beijing Institute of Technology (Grant No.~2022CX01002), and the Hebei Natural Science Foundation (Grant No.~A2025105003).
	Y.~Jiang was supported by the Hong Kong Research Grants Council (Project No.~JRFS2627-1S06).
	H.~Liu was supported by the General Research Fund of the Hong Kong Research Grants Council (Project Nos.~11311122, 11304224, and 11303125).
	S.~Zheng was supported by the CityU Research Enhancement Grants Postdoctoral Fellow Matching Fund (Grant No.~7020182).

	\medskip
	\noindent\textbf{Data availability statement.} No datasets were generated or analysed during this study.

	\medskip
	\noindent\textbf{AI disclosure.} The authors used ChatGPT (OpenAI) to improve the organization and exposition of the manuscript.
	Discussions with ChatGPT also helped refine several mathematical arguments, particularly in Section~\ref{sec:tatpat-recovery}.
	The authors take full responsibility for all mathematical statements and proofs.
	
	\bibliographystyle{plain}
	\bibliography{references}
	
\end{document}